\documentclass[10pt,twocolumn,letterpaper]{article}
\usepackage[pagenumbers]{cvpr}

\usepackage{placeins}

\definecolor{cvprblue}{rgb}{0.21,0.49,0.74}
\usepackage[breaklinks,colorlinks,allcolors=cvprblue]{hyperref}

\title{APPv2: Adaptive Patch Tokenization for Joint Operator Learning of Ship Flow and Hull Pressure}
\author{Fenglei Han, Wenhua Huo, Wangyuan Zhao\textsuperscript{*}, JiaYi Han, Jialin Wu\\
College of Shipbuilding Engineering, Harbin Engineering University\\
{\small \textsuperscript{*}Corresponding author: \href{mailto:zhaozuai@hrbeu.edu.cn}{\texttt{zhaozuai@hrbeu.edu.cn}}}}
\newcommand{\APPvTwoPreprint}{}

\begin{document}
\makeatletter
\twocolumn[{%
  \@maketitle
  \begin{center}
\begin{minipage}[c]{0.75\textwidth}
\centering
\begin{minipage}[c]{0.485\linewidth}
\centering
{\small\textbf{KCS}}\par\vspace{9.48pt}
\includegraphics[width=\linewidth,trim={18 11.3 204.75 0},clip]{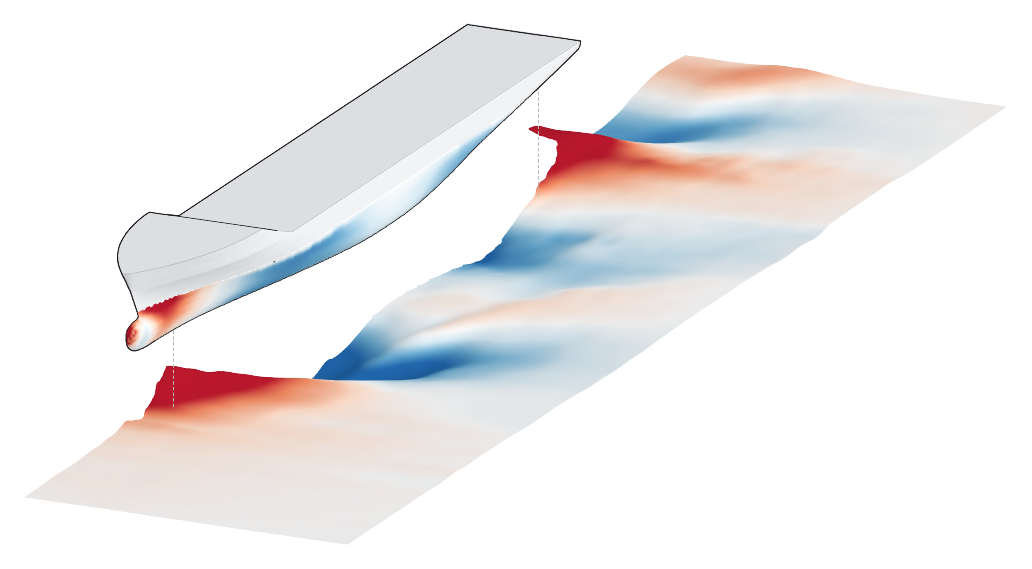}
\end{minipage}
\hfill
\begin{minipage}[c]{0.485\linewidth}
\centering
{\small\textbf{Workboat}}\par\vspace{8.42pt}
\includegraphics[width=\linewidth,trim={18 11.3 160.20 0},clip]{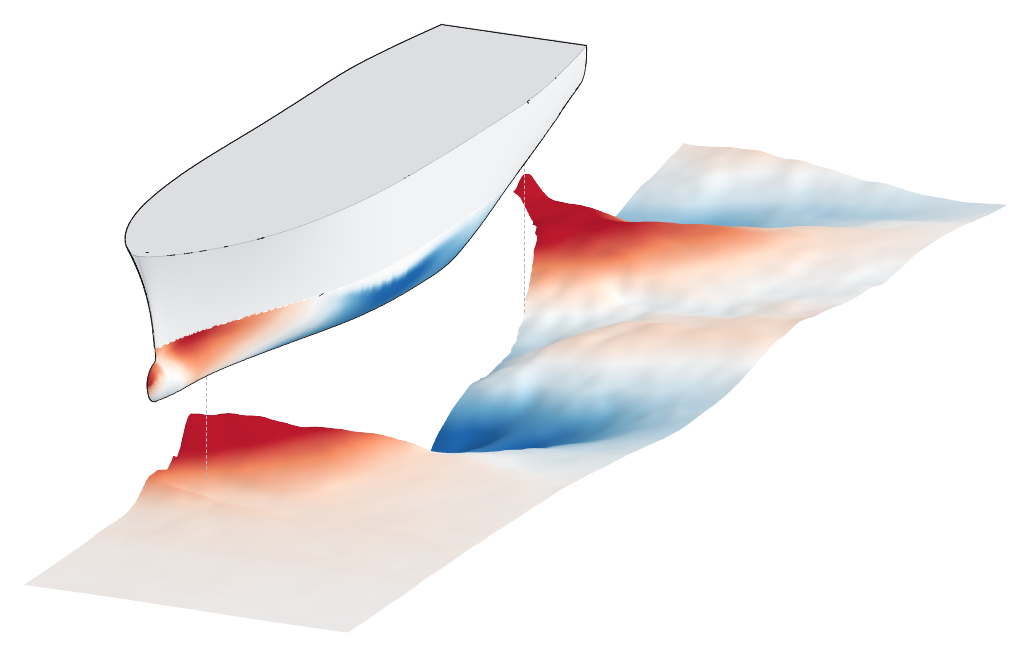}
\end{minipage}
\end{minipage}
\hfill
\begin{minipage}[c]{0.23\textwidth}
\centering
{\small\textbf{Training tokens}}\par\vspace{2pt}
\includegraphics[width=\linewidth,height=0.125\textheight]{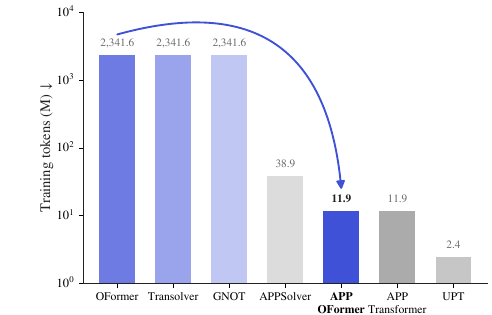}
\vspace{6pt}
{\small\textbf{Inference latency}}\par\vspace{2pt}
\includegraphics[width=\linewidth,height=0.125\textheight]{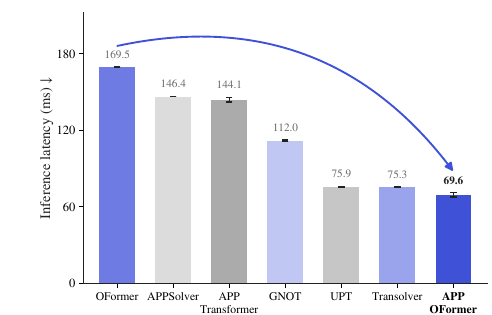}
\end{minipage}
\captionof{figure}{APPv2 jointly predicts free-surface waves and wetted-hull pressure with efficient neural operator tokenization. The left panels show APP-OFormer predictions for KCS at $Fr=0.26$ and Workboat at $Fr=0.30$, with the hull lifted above the wave field for visibility and wave elevation magnified five times. The right panels compare cumulative training tokens and inference latency across seven models. Relative to point-wise OFormer, APP-OFormer reduces training tokens from $2{,}341.6$ M to $11.9$ M and mean inference latency from $169.5$ ms to $69.6$ ms.}
\label{fig:teaser}
\end{center}

}]
\makeatother
\begin{abstract}
Iterative ship hydrodynamic design requires simultaneous evaluation of free-surface flows and hull surface pressures, yet the high computational cost of high-fidelity computational fluid dynamics simulations restricts rapid assessment across candidate hull forms and speeds. When processing large-scale, non-uniform dual-domain samplings, neural operators must balance discretization flexibility, computational efficiency, and fine local physical details near the hull waterline. We propose APPv2 and construct APP-OFormer by combining adaptive patch partitioning tokenization with an OFormer backbone for joint dual-domain operator learning. Guided by a hull-disturbance spatial prior, APP performs generalized quadtree partitioning across the free-surface domain and parameterized wetted hull surface, applying quadrature-weighted integral aggregation to condense dense samplings into a compact unified token sequence. Coupled with explicit operating-condition encoding and continuous coordinate queries, APP-OFormer jointly predicts five-channel free-surface fields and wetted-hull surface pressure coefficients. Evaluated on ShipBenchv2 under a matched forward computational budget, APP-OFormer uses 625 backbone tokens and achieves a Flow NRMSE of 59.79\% and a Hull $C_p$ RMSE of 0.0372. These results establish a neural operator tokenization method that balances efficiency and accuracy to support rapid ship hydrodynamic performance prediction.
\ifdefined\APPvTwoPreprint
Our code and dataset are publicly available at \url{https://github.com/wenhuahuo/APP-v2}.
\else
Our code and datasets will be released after acceptance.
\fi
\end{abstract}

\section{Introduction}
\label{sec:intro}

Early-stage ship design requires evaluating calm-water hydrodynamics across candidate hulls~\cite{larsson2013cfd,campana2006shape}, yet high-fidelity computational fluid dynamics simulations solving multiphase free-surface flows over refined volume meshes demand intensive mesh generation and hours of parallel transient time-marching to reach quasi-steady wave patterns, creating a severe computational bottleneck. To diagnose hydrodynamic differences across hull geometries and sailing operating conditions, designers must jointly predict two-dimensional free-surface wave fields and wetted-hull surface pressure distributions from hull geometry and operating parameters. Meanwhile, ship-generated free-surface flows exhibit a pronounced spatial scale disparity in which steep, localized wave elevation and velocity gradients near the bow and waterline coexist with a Kelvin wake system propagating across a broad downstream domain. Capturing both near-hull wave-making structures and far-field wake propagation therefore creates a multi-scale representation requirement combining fine local resolution with wide spatial coverage.

Neural operators offer a promising paradigm for fast physical field prediction~\cite{kovachki2023neural}, yet converting large-scale, non-uniform spatial samplings into a representation with controllable computational cost and high local fidelity remains an open challenge. Existing architectures navigate a fundamental trade-off between discretization flexibility and computational efficiency. Structured-grid operators~\cite{li2021fno} rely on regular topological domains that struggle to conform to curved hull surfaces and boundary-masked free-surface grids. Function-space and coordinate-wise operators~\cite{lu2021deeponet,li2023oformer,hao2023gnot,li2023gino} accommodate irregular point clouds and continuous coordinate queries, but their sequence length and attention cost scale directly with input sampling density. Conversely, latent-compression operators~\cite{wu2024transolver,alkin2024upt} condense point clouds into fixed global latent tokens or learned physical slices, reducing sequence length while overlooking the spatially varying disturbance structure of ship-generated wave fields. Joint calm-water hydrodynamic prediction therefore places simultaneous demands on the representation capacity, inference speed, and geometric flexibility of neural operators.

To address these challenges, we propose APP-OFormer, a joint dual-domain operator learning framework that predicts two-dimensional free-surface fields and wetted-hull surface pressure coefficients by integrating Adaptive Patch Partitioning, denoted as APP, with an OFormer~\cite{li2023oformer} backbone, as shown in Fig.~\ref{fig:main_framework}. Guided by a physical hull-disturbance prior, APP constructs an adaptive patch representation across the free-surface and wetted-hull domains, allocating fine patches to near-hull high-gradient regions and coarser patches to the far field to form a compact unified token sequence. Combined with explicit operating-condition encoding of the Froude and Reynolds numbers, the shared backbone captures coupled cross-domain physics across sailing speeds and supports continuous coordinate queries. Furthermore, we construct the ShipBenchv2 benchmark dataset, covering classic and morphed hull geometries across multiple Froude numbers for joint dual-domain evaluation. Our main contributions are summarized as follows:
\begin{itemize}
    \item We propose APP-OFormer, a joint neural operator framework that simultaneously predicts two-dimensional free-surface fields and wetted-hull surface pressure coefficients under explicit operating-condition encoding.
    \item We introduce Adaptive Patch Partitioning, a geometry-guided tokenization method that constructs adaptive patch representations under a hull-disturbance spatial prior to form a compact token sequence supporting continuous coordinate queries.
    \item We construct ShipBenchv2, a calm-water ship hydrodynamic benchmark comprising classic and morphed hull geometries across multiple sailing speeds with paired free-surface fields and wetted-hull pressure distributions.
\end{itemize}

\section{Related Work}
\label{sec:related_work}

\paragraph{Rapid Ship Performance Prediction.}
Rapid hydrodynamic evaluation across hull geometries and sailing speeds is central to early-stage ship design~\cite{campana2006shape,larsson2013cfd}, where surrogates have progressed from scalar resistance estimation to spatial field prediction. Classical empirical formulas~\cite{savitsky1964hydrodynamic,holtrop1978statistical,holtrop1982approximate} and statistical or machine-learning regressors for parametric hull optimization~\cite{liu2022multifidelity,bagazinski2023shipd,peri2024machine} estimate scalar resistance from principal dimension ratios or hull parameters, omitting local spatial flow structures. Deep learning approaches extend beyond scalar resistance prediction~\cite{cepowski2020prediction,ao2022artificial} to spatial flow inference, using transfer learning for propeller-plane wake velocity fields~\cite{lee2023transfer} and graph convolutions in ShipNet~\cite{odendaal2026shipnet} for hull surface pressure alongside potential-flow wave elevations. However, existing surrogates mainly target scalar indicators, local wake planes, or inviscid wave approximations on fixed discretizations, lacking coupled multi-channel viscous free-surface fields and wetted-hull pressure across complex hull forms. In contrast, our framework formulates calm-water hydrodynamic assessment as joint dual-domain operator learning to simultaneously predict five-channel free-surface fields and wetted-hull surface pressure coefficients across diverse hulls and speeds.

\paragraph{Neural Operators.}
Neural operators learn mappings between function spaces for partial differential equations~\cite{kovachki2023neural,berner2025principled} across regular-grid, arbitrary-query, and latent-space compression paradigms. Regular-grid operators parameterize spectral, multiscale, or convolutional kernels on structured Cartesian lattices~\cite{li2021fno,rahman2022uno,wen2022ufno,tripura2023wno,raonic2023cno}, yet uniform grid topologies limit conformity to curved hull surfaces and boundary-masked domains. Arbitrary-query operators accommodate irregular geometries and continuous target coordinates through branch-trunk projections, coordinate neural fields, or graph-to-grid mappings~\cite{lu2021deeponet,li2022geofno,li2023gino,serrano2023coral}, as well as linear or heterogeneous attention~\cite{cao2021choose,hao2023gnot,calvello2024continuum} in OFormer~\cite{li2023oformer}. However, point-wise tokenization in OFormer and related attention architectures scales sequence length and compute cost directly with sampling density. Latent-space compression operators alleviate this scaling by condensing dense point clouds into learned physics-aware slices in Transolver~\cite{wu2024transolver} or fixed latent tokens in UPT~\cite{alkin2024upt}, although global soft slicing and fixed latent arrays mix distant regions and obscure local physical structure. Our APP-OFormer combines localized quadrature patch tokens with the linear-attention query framework of OFormer to preserve near-hull physical structure at compact sequence lengths.

\paragraph{Adaptive Patch Partitioning.}
Following uniform image patching in the Vision Transformer~\cite{dosovitskiy2021vit}, adaptive tokenization methods in computer vision and fluid simulation allocate variable spatial resolution to concentrate computation on informative regions. Vision models reduce redundant background tokens through dynamic token pruning, quadtree attention hierarchies, and variable-size input patching~\cite{rao2021dynamicvit,tang2022quadtree,zhang2024adaptive,choudhury2025apt}. In fluid and turbulence simulation, where steep near-boundary gradients coexist with smooth far fields, multi-resolution neural solvers adapt token granularity via constraint-aware cell refinement in AMR-Transformer~\cite{xu2025amrtransformer}, wavelet-guided quadtree tokenization in WAMRViT~\cite{zhuang2026wamrvit}, and coupled coarse-to-fine patch operators in ScaleSplit-NO~\cite{qin2026scalesplit}. However, these visual and fluid strategies determine local refinement from observed pixel intensities or input physical field states, whereas calm-water hydrodynamic prediction from hull geometry and sailing conditions operates without input flow observations. Accordingly, APP derives adaptive patch layouts directly from a geometric hull-disturbance prior on the free surface and physical area metrics on the parameterized wetted hull.

\section{Method}
\label{sec:method}

\begin{figure*}[t]
\centering
\includegraphics[width=\textwidth]{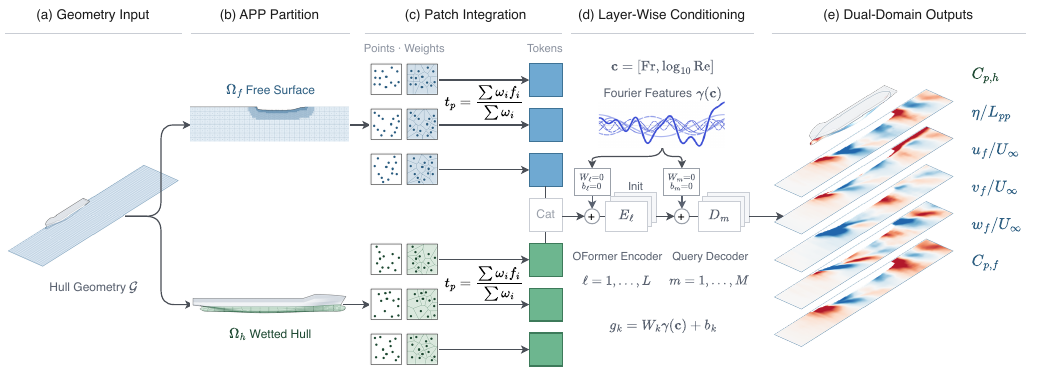}
\caption{Overview of APP-OFormer for joint free-surface and hull-pressure prediction. APP partitions geometric samples into adaptive patches and integrates each patch into a compact token. Layer-wise operating-condition encoding guides the shared operator backbone, and continuous query decoders produce free-surface fields and hull pressure coefficients.}
\label{fig:main_framework}
\end{figure*}

\subsection{Problem Formulation}
\label{sec:problem_formulation}

Evaluating calm-water ship hydrodynamic performance requires simultaneous access to the free-surface wave pattern and the wetted-hull surface pressure distribution. For a ship advancing at constant forward speed under fixed design draught with zero sinkage and zero trim, these two spatial fields are governed and coupled by a single incompressible free-surface flow solution, as detailed in Supplementary Material, Sec.~C.

We formulate the joint prediction task as a direct mapping from the hull geometry $\mathcal{G}$ and dimensionless sailing parameters to the two target spatial fields without input flow observations. For a ship of length between perpendiculars $L_{pp}$ advancing at speed $U_\infty$ in water of density $\rho_w$ and kinematic viscosity $\nu$ under gravitational acceleration $g$, the sailing condition is defined by the Froude number $Fr$ and Reynolds number $Re$. The geometric representation $\mathcal{G}$ comprises the two-dimensional free-surface query domain $\Omega_f \subset \mathbb{R}^2$ outside the hull waterline contour, indexed by ship-length-normalized horizontal coordinates $\mathbf{q}_f = (x / L_{pp}, y / L_{pp}) \in \Omega_f$, and the three-dimensional wetted hull surface $S_h \subset \mathbb{R}^3$ below the design draught, parameterized~\cite{floater2005surface} over normalized coordinates $\mathbf{q}_h = (u, v) \in \Omega_h \subset [0, 1]^2$ as detailed in Section~\ref{sec:joint_framework}. Denoting the underlying flow solution operator by $\mathcal{S}$ and the restriction operators onto the deformed free surface and the wetted hull surface by $\mathcal{O}_f$ and $\mathcal{O}_h$, the composite dual-domain operator $\mathcal{T}$ maps the shared inputs to the coupled output functions $\mathbf{y}_f$ and $y_h$:
\begin{equation}
\begin{aligned}
\mathcal{T} &= (\mathcal{O}_f, \mathcal{O}_h) \circ \mathcal{S} : (\mathcal{G}, Fr, Re) \longmapsto (\mathbf{y}_f, y_h), \\
Fr &= \frac{U_\infty}{\sqrt{g L_{pp}}}, \qquad Re = \frac{U_\infty L_{pp}}{\nu}.
\end{aligned}
\label{eq:joint_operator}
\end{equation}
The free-surface and wetted-hull outputs are defined as follows:
\begin{equation}
\begin{aligned}
\mathbf{y}_f(\mathbf{q}_f) &= \left[\frac{\eta}{L_{pp}},\frac{u_f}{U_\infty},\frac{v_f}{U_\infty},\frac{w_f}{U_\infty},C_{p,f}\right]^{\mathsf{T}}\!(\mathbf{q}_f) \in \mathbb{R}^5, \\
y_h(\mathbf{q}_h) &= C_{p,h}(\mathbf{q}_h) \in \mathbb{R}, \qquad
C_p = \frac{p_d}{\tfrac{1}{2}\rho_w U_\infty^2},
\end{aligned}
\label{eq:dual_domain_targets}
\end{equation}
where $p_d = p - \rho_w g h$ denotes the pressure after removing the hydrostatic pressure component from the total pressure $p$.

To approximate $\mathcal{T}$, we train the parameterized neural operator $\mathcal{T}_\theta$ in APP-OFormer via joint dual-domain supervision at arbitrary query coordinates $\mathbf{q}_f \in \Omega_f$ and $\mathbf{q}_h \in \Omega_h$:
\begin{equation}
\begin{aligned}
\min_{\theta}\; &\mathbb{E}\Big[\big\|\widehat{\mathbf{y}}_f - \mathbf{y}_f\big\|_{\Omega_f}^2 + \big\|\widehat{y}_h - y_h\big\|_{\Omega_h}^2\Big], \\
&\big(\widehat{\mathbf{y}}_f(\mathbf{q}_f), \widehat{y}_h(\mathbf{q}_h)\big) = \mathcal{T}_\theta(\mathcal{G}, Fr, Re)(\mathbf{q}_f, \mathbf{q}_h),
\end{aligned}
\label{eq:joint_objective}
\end{equation}
where $\|\cdot\|_{\Omega_f}$ and $\|\cdot\|_{\Omega_h}$ denote the domain-specific error norms over $\Omega_f$ and $\Omega_h$.

\subsection{Joint Dual-Domain Operator Learning Framework}
\label{sec:joint_framework}

\paragraph{Overall Framework.}

As shown in Fig.~\ref{fig:main_framework}, APP-OFormer separately partitions the sampling coordinates on $\Omega_f$ and the surface geometric features on $\Omega_h$ via Adaptive Patch Partitioning into $P_f$ free-surface patch tokens and $P_h$ hull patch tokens with two-dimensional centroids, as detailed in Section~\ref{sec:app_tokenization}. Domain-specific linear projections and learnable domain embeddings map the two-dimensional free-surface tokens and eight-dimensional hull tokens into a shared $d$-dimensional feature space, concatenating them into a unified dual-domain sequence $\mathbf{Z}^{(0)} \in \mathbb{R}^{(P_f + P_h) \times d}$ paired with patch centroids $\mathbf{C} \in \mathbb{R}^{(P_f + P_h) \times 2}$. A shared OFormer~\cite{li2023oformer} backbone then propagates dual-domain information across this sequence with explicit sailing-condition encoding to produce the shared latent representation $\mathbf{Z}^{(L)}$.

For continuous field decoding at arbitrary query coordinates $\mathbf{q}_f \in \Omega_f$ and $\mathbf{q}_h \in \Omega_h$, each two-dimensional query coordinate is embedded with Gaussian Fourier features and attends to $\mathbf{Z}^{(L)}$ and $\mathbf{C}$ through condition-adaptive linear cross-attention blocks with rotary position embeddings, evaluating queries independently without inter-query self-attention. Coordinate-aware residual propagator layers and two domain-specific prediction heads then map the decoded features to the five-channel free-surface field $\widehat{\mathbf{y}}_f(\mathbf{q}_f) \in \mathbb{R}^5$ and the hull pressure coefficient $\widehat{y}_h(\mathbf{q}_h) \in \mathbb{R}$. Under the joint objective in Eq.~\eqref{eq:joint_objective}, the training loss sums the standardized, quadrature-weighted mean squared errors over $\Omega_f$ and $\Omega_h$ with equal domain weights.

\paragraph{Condition-Adaptive Design.}

For an identical hull advancing at different speeds, the sampling coordinates on $\Omega_f$ and surface geometry on $S_h$ remain unchanged, yielding identical patch partitions and geometric tokens. Distinguishing speed-dependent wave patterns and pressure responses therefore requires explicit sailing-condition encoding. To mitigate the spectral bias of linear projections on low-dimensional scalars~\cite{tancik2020fourier}, we standardize the operating-condition vector $\mathbf{c} = [Fr, \log_{10} Re]^{\mathsf{T}} \in \mathbb{R}^2$ and project it with a fixed Gaussian random frequency matrix $\mathbf{B} \in \mathbb{R}^{2 \times m}$ into a sinusoidal condition representation $\boldsymbol{\gamma}(\mathbf{c}) \in \mathbb{R}^{2m}$. Rather than single-point input concatenation whose conditioning signal weakens across depth, we follow layer-wise timestep injection in denoising diffusion models~\cite{ho2020ddpm} and add a block-specific linear projection of $\boldsymbol{\gamma}(\mathbf{c})$ at the entrance of every pre-normalized encoder and decoder block. To avoid perturbing early feature transformations with random conditional projections, we draw on zero-initialized conditional connections~\cite{zhang2023controlnet} and initialize the projection weights $\mathbf{W}_\ell = \mathbf{0} \in \mathbb{R}^{d \times 2m}$ and biases $\mathbf{b}_\ell = \mathbf{0} \in \mathbb{R}^d$ of each block $\ell$ to zero:
\begingroup
\setlength{\abovedisplayskip}{3pt}
\setlength{\abovedisplayshortskip}{2pt}
\setlength{\belowdisplayskip}{5pt}
\begin{equation}
\begin{aligned}
\boldsymbol{\gamma}(\mathbf{c}) &= \big[ \sin(2\pi \mathbf{B}^{\mathsf{T}} \mathbf{c})^{\mathsf{T}},\, \cos(2\pi \mathbf{B}^{\mathsf{T}} \mathbf{c})^{\mathsf{T}} \big]^{\mathsf{T}}, \\
\widetilde{\mathbf{H}}^{(\ell)} &= \mathbf{H}^{(\ell)} + \mathbf{1}\big(\mathbf{W}_\ell \boldsymbol{\gamma}(\mathbf{c}) + \mathbf{b}_\ell\big)^{\mathsf{T}},
\end{aligned}
\label{eq:condition_injection}
\end{equation}
\endgroup
where $\mathbf{H}^{(\ell)}$ denotes the input token or query matrix of block $\ell$ and $\mathbf{1}$ broadcasts the condition vector across spatial positions, allowing speed-dependent modulation to be learned progressively from an unperturbed initialization.

Because hull pressure is defined on a curved surface $S_h \subset \mathbb{R}^3$, we parameterize the symmetry-truncated wetted half-hull below the design draught $T$ onto a consistent two-dimensional chart $\mathbf{q}_h = (u, v) \in \Omega_h \subset [0, 1]^2$, while pairing $\mathbf{q}_h$ with ship-length-normalized positions $\widetilde{\mathbf{x}}_h = (x / L_{pp}, y / L_{pp}, z / L_{pp})$ and outward unit normals $\mathbf{n}_h = (n_x, n_y, n_z)$ into an eight-dimensional surface feature vector $\mathbf{f}_h$:
\begin{equation}
\begin{aligned}
u &= \frac{x}{L_{pp}}, \qquad v = \frac{s_{\mathrm{keel}}(x, y, z)}{s_{\mathrm{wl}}(x)} \in [0, 1], \\
\mathbf{f}_h &= \big[ u,\, v,\, \widetilde{\mathbf{x}}_h^{\mathsf{T}},\, \mathbf{n}_h^{\mathsf{T}} \big]^{\mathsf{T}} \in \mathbb{R}^8,
\end{aligned}
\label{eq:hull_uv_representation}
\end{equation}
where $u$ is the normalized longitudinal station, $s_{\mathrm{keel}}(x, y, z)$ is the sectional geodesic arc length from the keel centerline, and $s_{\mathrm{wl}}(x)$ is the sectional arc length from the keel to the design waterline at station $u$. Mapping the keel to $v = 0$ and the design waterline to $v = 1$ provides a unified $[0, 1]^2$ domain for surface patch partitioning and continuous pressure queries, whereas aggregating $\widetilde{\mathbf{x}}_h$ and $\mathbf{n}_h$ into hull tokens retains the three-dimensional positions and surface orientations that differentiate distinct vessels within the shared backbone.

\subsection{Adaptive Patch Partitioning}
\label{sec:app_tokenization}

The joint framework receives dense spatial samples spanning localized near-hull wave structures and the extended far-field wake. Whereas point-wise tokenization scales encoding cost directly with sampling density, APP allocates resolution according to local physical variation through geometry-controlled patch partitioning and quadrature-weighted feature aggregation, following the integral view of sampled function spaces in neural operators~\cite{li2020graphkernel}.

Given sampled points $\{\mathbf{p}_i\}_{i=1}^{N}$ in a two-dimensional parameter domain $\mathcal{D}\subset\mathbb{R}^2$ with input features $\mathbf{f}_i$ and physical quadrature weights $\omega_i$, partitioning begins from a root region covering $\mathcal{D}$. Each node region $R$ with sample index set $\mathcal{I}_R$ and parametric side lengths $\ell_1(R)$ and $\ell_2(R)$ undergoes generalized quadtree partitioning that recursively bisects the longer parameter axis at its midpoint into two child regions. A nonempty leaf forms a Patch when its ship-length-normalized physical side length $s(R)$ meets the local size tolerance $\tau_R$ or when the recursion depth reaches $12$:
\begin{equation}
a^*(R)=\underset{a\in\{1,2\}}{\arg\max}\;\ell_a(R), \qquad
s(R)\leq \tau_R,
\label{eq:app_partition_rule}
\end{equation}
where $a^*(R)$ is the bisection axis. Because $s(R)$ is normalized by $L_{pp}$, the stopping condition is governed by geometric scale and decoupled from the sample count within each Patch.

On the free surface, $s_f(R)=\max\{\ell_1(R),\ell_2(R)\}$ and $\tau_R=\min_{i\in\mathcal{I}_R}h_{\mathrm{tier}}^*(\delta_i)$ are governed by the dimensionless distance from horizontal position $\mathbf{x}$ to the projected hull waterline contour $\Gamma$:
\begin{equation}
\delta(\mathbf{x})=\frac{\operatorname{dist}(\mathbf{x},\Gamma)}{L_{pp}}.
\label{eq:hull_distance}
\end{equation}
Using two distance refinement thresholds of $0.05$ and $0.20$, APP applies three dimensionless Patch size settings of $0.02$, $0.05$, and $0.15$ with dimensional Patch size $h=L_{pp}h_{\mathrm{tier}}^*(\delta)$ to allocate more tokens to the near-hull region:
\begin{equation}
h_{\mathrm{tier}}^*(\delta)=
\begin{cases}
0.02, & 0\leq\delta<0.05,\\
0.05, & 0.05\leq\delta<0.20,\\
0.15, & \delta\geq0.20.
\end{cases}
\label{eq:free_surface_size_tiers}
\end{equation}
These refinement thresholds and size settings are determined by the hull-disturbance prior, with statistical fitting details provided in Supplementary Material, Sec.~A. This rule allocates fine Patches near the hull and coarser Patches in the far field directly from hull geometry and sampling coordinates at inference.

Each Patch $P$ with sample set $\mathcal{I}_P$ is condensed into a single token $\mathbf{t}_P$ and two-dimensional quadrature centroid $\mathbf{c}_P$ via quadrature-weighted integration:
\begin{equation}
\begin{aligned}
\mathbf{t}_P&=\frac{\sum_{i\in\mathcal{I}_P}\omega_i\mathbf{f}_i}{\sum_{i\in\mathcal{I}_P}\omega_i}
\approx\frac{1}{|P|}\int_P\mathbf{f}(\mathbf{p})\,\mathrm{d}\mathbf{p},\\
\mathbf{c}_P&=\frac{\sum_{i\in\mathcal{I}_P}\omega_i\mathbf{p}_i}{\sum_{i\in\mathcal{I}_P}\omega_i}.
\end{aligned}
\label{eq:patch_integration}
\end{equation}
On the free surface, $\mathbf{f}_i=\mathbf{p}_i$ consists of horizontal coordinates alone, so $\mathbf{t}_P=\mathbf{c}_P$. On the wetted hull, aggregation acts on the eight-dimensional geometric feature vector $\mathbf{f}_h$ in Eq.~\eqref{eq:hull_uv_representation}.

The two domains instantiate this shared procedure with their respective physical metrics. Free-surface partitioning uses horizontal-area quadrature weights under the distance tiers in Eq.~\eqref{eq:free_surface_size_tiers}, whereas wetted-hull partitioning operates in the common UV chart with vertex-area weights and a fixed physical arc-length tolerance $\tau_R = 0.05$. To account for local stretching of the UV parameterization on a hull node $R$, the effective physical side length is evaluated from its $L_{pp}^2$-normalized surface area $A_R=\sum_{i\in\mathcal{I}_R}\omega_i$:
\begin{equation}
s_h(R)=\max\{\Delta u_R,\Delta v_R\}
\sqrt{\frac{A_R}{\Delta u_R\Delta v_R}}.
\label{eq:hull_physical_size}
\end{equation}
Because Patch boundaries are determined by geometry and physical tolerances, varying the input sampling density primarily alters the quadrature points per Patch while preserving the spatial partition structure. Downstream, the continuous coordinate decoder evaluates each target location from its coordinates and the shared latent tokens independently of the input lattice and query ordering~\cite{li2020graphkernel,li2023gino}, connecting resolution-flexible geometric encoding to continuous dual-domain queries.

\subsection{ShipBenchv2 Dataset Construction}
\label{sec:shipbenchv2}

Training a generalizable dual-domain neural operator requires a dataset spanning diverse hull topologies and hydrodynamic regimes. We collect $11$ classic hull geometries from Huo et al.~\cite{huo2026nl2hull}, covering containerships, tankers, and high-speed craft, among others. Whereas localized free-form deformation (FFD)~\cite{sederberg1986ffd} on a single parent hull mainly perturbs local shape and keeps the flow response near the baseline vessel, cross-hull operator learning demands broader variation in global hull forms and wave-making patterns. To expand geometric diversity across vessel families, we perform inter-hull morphing across all $55$ pairs of the $11$ classic parent hulls by resampling each parent onto a common station-section grid and linearly blending normalized hull lines, principal dimensions, and design Froude numbers with interpolation weights $w \in \{0.25, 0.50, 0.75\}$, as detailed in Supplementary Material, Sec.~D. All quasi-steady free-surface flow fields and wetted-hull pressure distributions are generated using an OpenFOAM~\cite{weller1998tensorial} two-phase numerical workflow validated on the KCS towing-tank benchmark~\cite{larsson2013cfd,hino2021tokyo,kim2021kcs}, with solver validation, batch production, and label extraction protocols provided in Supplementary Material, Secs.~B and D. In total, ShipBenchv2 comprises $224$ quasi-steady snapshots across $169$ hull geometries, combining $66$ classic-hull cases across six Froude numbers per hull with $158$ morphed-hull cases at their interpolated design conditions, spanning $Fr \in [0.085, 0.55]$ and $Re \in [1.2 \times 10^6, 2.5 \times 10^7]$. We evaluate models across three non-overlapping splits: a random $190/34$ split, a leave-one-hull-out split holding out all $6$ KVLCC2 cases against $218$ training cases, and a leave-design-Froude-out split holding out the $11$ classic hulls at their design Froude numbers against $213$ training cases, with each held-out partition serving as the validation set for model selection and reporting.

\section{Experiments}
\label{sec:experiments}

\subsection{Experimental Setup}
\label{sec:exp_setup}

We evaluate APP-OFormer against six neural operator baselines on the joint dual-domain hydrodynamic prediction task: OFormer~\cite{li2023oformer}, Transolver~\cite{wu2024transolver}, GNOT~\cite{hao2023gnot}, UPT~\cite{alkin2024upt}, APP-Transformer, and APPSolver~\cite{huo2026appsolver}. Within our patch-based family, APP-Transformer applies APP to a standard Transformer backbone, whereas APPSolver~\cite{huo2026appsolver} represents an earlier adaptive patch architecture. For a fair comparison, all seven models adopt the unified dual-domain task formulation, operating-condition encoding, and equal-weight loss defined in Sections~\ref{sec:problem_formulation} and~\ref{sec:joint_framework} under an identical training protocol and a matched forward computation budget. Anchored to APP-OFormer at $251.41\text{ GFLOPs}$, we calibrate the backbone width and depth of each baseline while preserving its native tokenization scheme, yielding single-sample forward costs from $249.36$ to $259.31\text{ GFLOPs}$.

All experiments are conducted on ShipBenchv2 across the random, leave-one-hull-out KVLCC2, and leave-design-Froude-out splits defined in Section~\ref{sec:shipbenchv2}, with normalization statistics fitted on the training partition of each split. Every model is trained for $100$ epochs across random seeds $0$, $1$, and $2$ with batch size $1$ on a single NVIDIA RTX A6000 GPU using AdamW with weight decay $10^{-4}$ and a constant learning rate of $10^{-3}$ for six models and $10^{-4}$ for APPSolver. Each training step samples $4{,}096$ free-surface queries and all wetted-hull vertices, validation runs every $5$ epochs with $16{,}384$ free-surface queries and all hull vertices, and the lowest-validation-loss checkpoint is evaluated at full spatial density. Additional implementation details are provided in Supplementary Material, Sec.~F.

We report the mean and sample standard deviation across the three seeds for three quadrature-pooled metrics: Flow NRMSE in percent, wetted-hull surface pressure Hull $C_p$ RMSE, and dimensional wave elevation $\eta$ RMSE in millimeters. Flow NRMSE aggregates the five free-surface channels as $\sqrt{\frac{1}{5}\sum_{c=1}^{5} \mathrm{NRMSE}_c^2} \times 100\%$, where $\mathrm{NRMSE}_c$ is the quadrature-weighted root-mean-square error of channel $c$ normalized by its pooled target standard deviation.

\subsection{Main Comparison}
\label{sec:main_comparison}

\begin{figure*}[t]
\centering
\includegraphics[width=\textwidth,trim={0 7.2 0 0},clip]{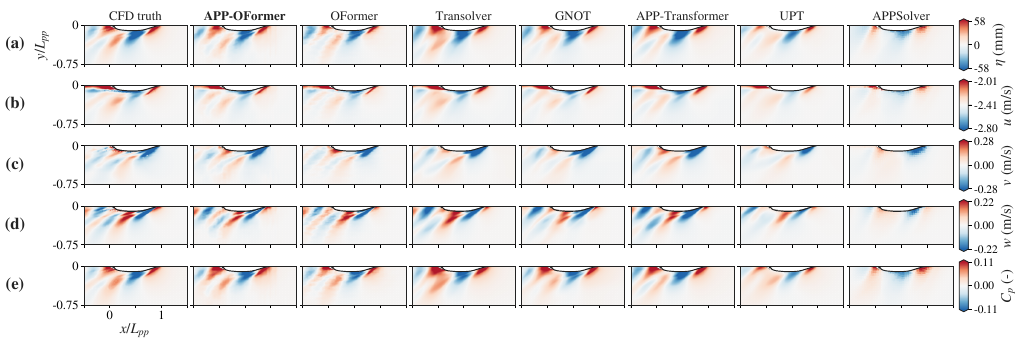}
\caption{Qualitative comparison of free-surface predictions on a held-out case. Rows show wave elevation, three velocity components, and free-surface pressure coefficient. APP-OFormer reproduces the near-hull gradients and dominant wave structures in the CFD reference.}
\label{fig:main_field_comparison}
\end{figure*}

We benchmark all seven neural operators on the primary random split under the matched forward GFLOPs budget. Table~\ref{tab:main_comparison} compares backbone token counts and dual-domain prediction errors, while Fig.~\ref{fig:teaser} compares training token volume and inference latency. Qualitative comparisons of free-surface flow fields and wetted-hull pressure distributions are shown in Fig.~\ref{fig:main_field_comparison} and Supplementary Material, Sec.~E.

\begin{table}[t]
\centering
\caption{Joint prediction accuracy and token complexity on the ShipBenchv2 random split.}
\label{tab:main_comparison}
\footnotesize
\setlength{\tabcolsep}{2.2pt}
\begin{tabular}{@{}lrcc@{}}
\toprule
Model & Tokens & Flow NRMSE $\downarrow$ & Hull $C_p$ RMSE $\downarrow$ \\
\midrule
APP-OFormer & $625$ & $\mathbf{59.79 {\pm} 0.60}$ & $0.0372 {\pm} 0.0008$ \\
OFormer~\cite{li2023oformer} & $123{,}241$ & $59.86 {\pm} 2.29$ & $0.0488 {\pm} 0.0015$ \\
Transolver~\cite{wu2024transolver} & $123{,}241$ & $62.40 {\pm} 0.38$ & $\mathbf{0.0357 {\pm} 0.0010}$ \\
GNOT~\cite{hao2023gnot} & $123{,}241$ & $64.17 {\pm} 1.82$ & $0.0360 {\pm} 0.0025$ \\
APP-Transformer & $625$ & $65.87 {\pm} 2.09$ & $0.0429 {\pm} 0.0026$ \\
UPT~\cite{alkin2024upt} & $128$ & $73.20 {\pm} 0.41$ & $0.0470 {\pm} 0.0016$ \\
APPSolver~\cite{huo2026appsolver} & $2{,}048$ & $85.83 {\pm} 3.19$ & $0.0626 {\pm} 0.0015$ \\
\bottomrule
\end{tabular}
\end{table}

As shown in Table~\ref{tab:main_comparison} and Fig.~\ref{fig:teaser}, APP-OFormer condenses the dual-domain spatial inputs into $625$ patch tokens, achieving a $197.2$-fold token compression relative to point-wise operators and reducing mean inference latency to $69.6\text{ ms}$ compared with $169.5\text{ ms}$ for point-wise OFormer. With this compact sequence, APP-OFormer attains the lowest Flow NRMSE of $59.79 \pm 0.60\%$ while decoding continuous wetted-hull surface pressure with a Hull $C_p$ RMSE of $0.0372 \pm 0.0008$, substantially outperforming OFormer at $0.0488 \pm 0.0015$. Consistent with these metrics, Fig.~\ref{fig:main_field_comparison} and the hull-pressure visualizations in Supplementary Material, Sec.~E confirm that APP-OFormer faithfully captures near-field Kelvin wave patterns alongside bow stagnation peaks and midship suction zones across diverse hull geometries.

\subsection{Analysis Experiments}
\label{sec:analysis_experiments}

\paragraph{Multi-Resolution Evaluation.}
\label{sec:multires_eval}

To examine robustness across varying spatial discretization densities, we train the five top-performing models on the random split by randomly sampling stride $1$ or stride $2$ at each epoch, and evaluate them across strides $1$, $2$, $4$, and $8$ with synchronous subsampling of input point clouds and output queries. Table~\ref{tab:multires_eval} reports the resulting Flow NRMSE across the four resolution tiers.

\begin{table}[t]
\centering
\caption{Multi-resolution evaluation in Flow NRMSE across spatial subsampling strides $1$, $2$, $4$, and $8$ for models trained with strides $1$ and $2$.}
\label{tab:multires_eval}
\footnotesize
\setlength{\tabcolsep}{3.5pt}
\begin{tabular}{@{}lcccc@{}}
\toprule
 & \multicolumn{4}{c}{Flow NRMSE $\downarrow$} \\
\cmidrule(l){2-5}
Model & Stride $1$ & Stride $2$ & Stride $4$ & Stride $8$ \\
\midrule
APP-OFormer & $\mathbf{60.22}$ & $\mathbf{60.04}$ & $\mathbf{62.85}$ & $85.62$ \\
OFormer~\cite{li2023oformer} & $60.64$ & $60.18$ & $68.27$ & $82.09$ \\
GNOT~\cite{hao2023gnot} & $64.10$ & $63.84$ & $64.68$ & $\mathbf{66.42}$ \\
Transolver~\cite{wu2024transolver} & $64.49$ & $64.16$ & $65.51$ & $72.78$ \\
APP-Transformer & $67.90$ & $67.68$ & $68.13$ & $70.48$ \\
\bottomrule
\end{tabular}
\end{table}

As shown in Table~\ref{tab:multires_eval}, APP-OFormer maintains the lowest Flow NRMSE across strides $1$, $2$, and $4$, whereas under extremely sparse subsampling at stride $8$, GNOT maintains the best performance.

\paragraph{APP is Token Compressor.}
\label{sec:app_migration}

To examine the relationship between the explicit token compression of APP and the implicit latent compression of baseline backbones, we replace the native point-cloud frontends of Transolver and UPT with our dual-domain APP tokenizer to construct APP-Transolver and APP-UPT while keeping their backbone widths and depths unchanged. Table~\ref{tab:app_migration} compares the native and migrated models.

\begin{table}[t]
\centering
\caption{Comparison of Transolver and UPT against APP-Transolver and APP-UPT on the random split.}
\label{tab:app_migration}
\footnotesize
\setlength{\tabcolsep}{2.8pt}
\begin{tabular}{@{}lrrcc@{}}
\toprule
Model & Tokens & GFLOPs & Flow NRMSE $\downarrow$ & $\eta$ RMSE $\downarrow$ \\
\midrule
Transolver~\cite{wu2024transolver} & $123{,}241$ & $259.31$ & $62.40 {\pm} 0.38$ & $3.372 {\pm} 0.115$ \\
APP-Transolver & $625$ & $283.90$ & $70.00 {\pm} 1.24$ & $4.303 {\pm} 0.158$ \\
UPT~\cite{alkin2024upt} & $128$ & $257.14$ & $73.20 {\pm} 0.41$ & $4.583 {\pm} 0.051$ \\
APP-UPT & $625$ & $175.06$ & $73.69 {\pm} 1.12$ & $4.705 {\pm} 0.203$ \\
\bottomrule
\end{tabular}
\end{table}

Table~\ref{tab:app_migration} shows that APP-Transolver reduces tokens from $123{,}241$ to $625$, with Flow NRMSE increasing from $62.40\%$ to $70.00\%$. APP-UPT uses more tokens and yields slightly higher error than native UPT. These results suggest comparable compression effects between APP and the implicit compression mechanisms.

\paragraph{Generalization Evaluation.}
\label{sec:generalization}

To evaluate generalization across unseen operating speeds and hull geometries, we compare the five top-performing models across the random split, the leave-one-hull-out KVLCC2 split, and the leave-design-Froude-out split in Table~\ref{tab:generalization}.

\begin{table}[t]
\centering
\caption{Generalization in Flow NRMSE in percent across the random, KVLCC2-out, and design-Froude-out splits.}
\label{tab:generalization}
\footnotesize
\setlength{\tabcolsep}{2.2pt}
\begin{tabular}{lccc}
\toprule
Model & Random $\downarrow$ & KVLCC2-Out $\downarrow$ & Design-$Fr$-Out $\downarrow$ \\
\midrule
APP-OFormer & $\mathbf{59.79 {\pm} 0.60}$ & $78.60 {\pm} 3.36$ & $\mathbf{57.88 {\pm} 1.44}$ \\
OFormer~\cite{li2023oformer} & $59.86 {\pm} 2.29$ & $\mathbf{75.49 {\pm} 3.54}$ & $58.01 {\pm} 0.06$ \\
Transolver~\cite{wu2024transolver} & $62.40 {\pm} 0.38$ & $78.48 {\pm} 3.10$ & $60.82 {\pm} 0.37$ \\
GNOT~\cite{hao2023gnot} & $64.17 {\pm} 1.82$ & $88.87 {\pm} 13.73$ & $62.97 {\pm} 1.89$ \\
APP-Transformer & $65.87 {\pm} 2.09$ & $81.72 {\pm} 2.14$ & $61.93 {\pm} 2.18$ \\
\bottomrule
\end{tabular}
\end{table}

Table~\ref{tab:generalization} shows that on the leave-design-Froude-out split, where models interpolate across sailing speeds for the $11$ classic hulls, APP-OFormer achieves the lowest Flow NRMSE of $57.88 \pm 1.44\%$. Conversely, holding out all six Froude numbers of the full-form tanker KVLCC2 poses a more challenging geometric generalization setting for all models, increasing Flow NRMSE across the board as detailed in Table~\ref{tab:generalization}.

\paragraph{Downstream Resistance Prediction of Ship Hull Variants.}
\label{sec:kcs_application}

\begin{figure}[t]
\centering
\includegraphics[width=0.95\linewidth,height=0.385\linewidth]{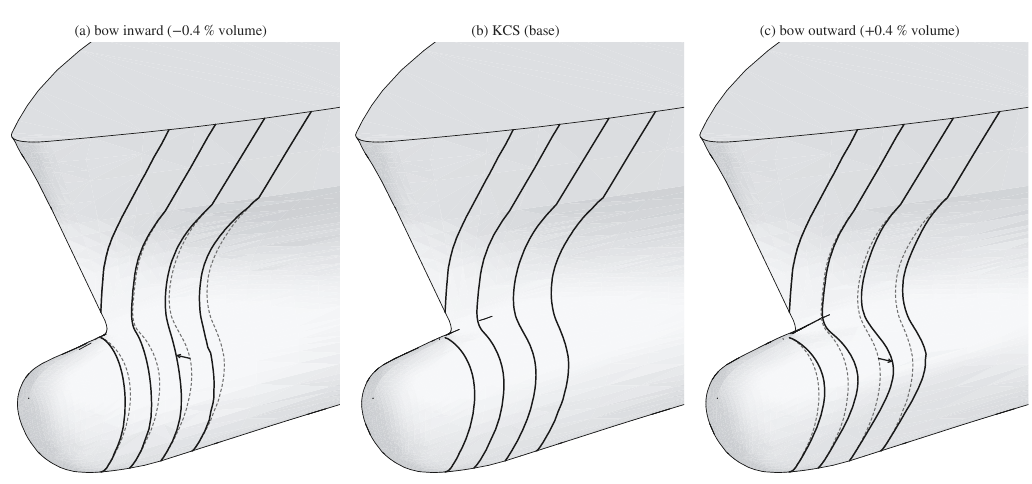}
\caption{KCS bow variants generated by FFD, with approximately $\pm0.4\%$ changes in displaced volume relative to the baseline hull.}
\label{fig:kcs_bow_variants}
\end{figure}

To verify that the model meets the demand for rapid hull form iteration, we evaluate its resistance prediction performance on two out-of-distribution hull variants in a realistic design scenario. Specifically, we generate outward-expanded and inward-contracted bow variants of the benchmark KCS hull at $Fr = 0.26$ via FFD~\cite{sederberg1986ffd}, as shown in Fig.~\ref{fig:kcs_bow_variants}. We compute the axial pressure load $D = -2\sum_i p_i n_{i,x} A_i$ integrated over the wetted bow window satisfying $z \leq T$ and $x \geq 0.90\,L_{pp}$ at dynamic pressure $\tfrac{1}{2}\rho_w U_\infty^2 = 2410.0\text{ Pa}$, and compare APP-OFormer predictions against OpenFOAM references in Table~\ref{tab:kcs_application}.

\begin{table}[t]
\centering
\caption{CFD and APP-OFormer axial pressure loads over the wetted bow window $z \leq T$, $x \geq 0.90\,L_{pp}$ for the baseline KCS and two bow variants at $Fr = 0.26$.}
\label{tab:kcs_application}
\footnotesize
\setlength{\tabcolsep}{2.5pt}
\begin{tabular}{lccc}
\toprule
Hull Geometry & CFD Load, $\mathrm{N}$ & Model Load, $\mathrm{N}$ & Relative Error \\
\midrule
Baseline KCS & $27.372$ & $28.373$ & $+3.7\%$ \\
Outward-expanded bow & $25.103$ & $24.412$ & $-2.8\%$ \\
Inward-contracted bow & $34.171$ & $32.430$ & $-5.1\%$ \\
\bottomrule
\end{tabular}
\end{table}

As shown in Table~\ref{tab:kcs_application}, APP-OFormer predicts the local bow-window pressure loads across the three hulls with relative errors within $5.1\%$ of CFD, demonstrating its application potential for rapid hull form iteration.

\FloatBarrier

\subsection{Ablation Studies}
\label{sec:ablation_studies}

\paragraph{Hull Fusion Framework.}
\label{sec:ablation_hull_fusion}

To evaluate the contribution of underwater hull geometry and joint dual-domain supervision in APP-OFormer, we compare the full joint dual-domain model against a variant with dual-domain inputs and free-surface output, as well as a flow-only model on the random split in Table~\ref{tab:ablation_hull_fusion}.

\begin{table}[t]
\centering
\caption{Ablation on the dual-domain hull fusion framework on the random split.}
\label{tab:ablation_hull_fusion}
\footnotesize
\setlength{\tabcolsep}{2.0pt}
\begin{tabular}{@{}lccc@{}}
\toprule
Variant & Flow NRMSE $\downarrow$ & Hull $C_p$ RMSE $\downarrow$ & $\eta$ RMSE $\downarrow$ \\
\midrule
Joint dual-domain & $\mathbf{59.79 {\pm} 0.60}$ & $\mathbf{0.0372 {\pm} 0.0008}$ & $\mathbf{3.193 {\pm} 0.177}$ \\
Flow + hull input & $59.84 {\pm} 1.78$ & N/A & $3.280 {\pm} 0.268$ \\
Flow-only & $64.17 {\pm} 1.22$ & N/A & $3.887 {\pm} 0.163$ \\
\bottomrule
\end{tabular}
\end{table}

Table~\ref{tab:ablation_hull_fusion} demonstrates that incorporating three-dimensional wetted-hull geometric tokens substantially reduces free-surface prediction error compared with the flow-only baseline, and joint dual-domain supervision achieves the best overall accuracy while simultaneously enabling hull surface pressure prediction.

\paragraph{Patch Partitioning.}
\label{sec:ablation_partition}

To assess our distance-tiered Adaptive Patch Partitioning strategy, we compare adaptive partitioning against uniform physical-size partitioning at $0.10\,L_{pp}$ and learned soft-assignment tokenization similar to Transolver~\cite{wu2024transolver} with $512$ learnable free-surface tokens in Table~\ref{tab:ablation_partition}.

\begin{table}[t]
\centering
\caption{Ablation on free-surface tokenization strategies in APP-OFormer on the ShipBenchv2 random split.}
\label{tab:ablation_partition}
\footnotesize
\setlength{\tabcolsep}{2.0pt}
\begin{tabular}{@{}lrcc@{}}
\toprule
Strategy & Tokens & Flow NRMSE $\downarrow$ & Hull $C_p$ RMSE $\downarrow$ \\
\midrule
Adaptive & $625$ & $\mathbf{59.79 \pm 0.60}$ & $\mathbf{0.0372 \pm 0.0008}$ \\
Uniform & $576$ & $60.28 \pm 2.69$ & $0.0380 \pm 0.0019$ \\
Learned soft-assignment & $576$ & $70.48 \pm 2.39$ & $0.0556 \pm 0.0011$ \\
\bottomrule
\end{tabular}
\end{table}

As shown in Table~\ref{tab:ablation_partition}, explicit geometry-driven partitioning markedly outperforms learned soft-assignment tokenization, and distance-tiered adaptive patch partitioning achieves the lowest error and cross-seed variance across both error metrics by allocating finer resolution near the hull waterline.

\paragraph{Operating-Condition Fusion.}
\label{sec:ablation_conditioning}

To study the effect of operating-condition injection across sailing speeds, we compare five conditioning strategies in APP-OFormer on the random split in Table~\ref{tab:ablation_conditioning}: layer-wise Fourier addition, condition cross-attention, AdaLN-Zero modulation, sequence-level condition token concatenation, and an unconditioned baseline.

\begin{table}[t]
\centering
\caption{Ablation on operating-condition fusion mechanisms on the random split.}
\label{tab:ablation_conditioning}
\footnotesize
\setlength{\tabcolsep}{3.0pt}
\begin{tabular}{@{}lccc@{}}
\toprule
Conditioning & Flow NRMSE $\downarrow$ & Hull $C_p$ RMSE $\downarrow$ & $\eta$ RMSE $\downarrow$ \\
\midrule
Fourier addition & $\mathbf{59.79 {\pm} 0.60}$ & $0.0372 {\pm} 0.0008$ & $\mathbf{3.193 {\pm} 0.177}$ \\
Cross-attention & $61.97 {\pm} 1.12$ & $0.0353 {\pm} 0.0013$ & $3.724 {\pm} 0.247$ \\
AdaLN-Zero & $62.24 {\pm} 1.63$ & $\mathbf{0.0349 {\pm} 0.0007}$ & $3.600 {\pm} 0.167$ \\
Condition token & $76.57 {\pm} 0.85$ & $0.0398 {\pm} 0.0007$ & $6.301 {\pm} 0.147$ \\
No conditioning & $76.79 {\pm} 0.89$ & $0.0393 {\pm} 0.0006$ & $6.416 {\pm} 0.259$ \\
\bottomrule
\end{tabular}
\end{table}

Table~\ref{tab:ablation_conditioning} confirms that explicit layer-wise operating-condition encoding substantially outperforms single condition-token concatenation and the unconditioned baseline, with layer-wise Fourier addition achieving the lowest Flow NRMSE of $59.79 \pm 0.60\%$ and the lowest wave elevation $\eta$ RMSE of $3.193 \pm 0.177\text{ mm}$.

\section{Conclusion}
\label{sec:conclusion}

We present APPv2 for joint operator learning of calm-water ship free-surface flows and wetted-hull pressures. By combining APP adaptive patch tokenization under a hull-disturbance prior with the shared APP-OFormer framework, explicit operating-condition encoding, and continuous coordinate queries, our method maps dense dual-domain inputs to compact patch tokens and reduces the cost of dense point sets. Experiments on ShipBenchv2 show that APP-OFormer achieves high accuracy with strong token compression, fast inference, and reliable bow load prediction on hull variants. Thus, this method supports rapid ship hydrodynamic prediction and hull design iteration.

\section*{LLM Usage Statement}
We used DeepSeek, Gemini, Kimi, and OpenAI models to assist with language editing, related-work searches, code implementation, monitoring long-running experiments, and organizing experimental data. The authors reviewed and verified all outputs and take full responsibility for the research and manuscript.

\section*{Code and Data Availability}
The source code is available at \url{https://github.com/wenhuahuo/APP-v2}.
The ShipBenchv2 dataset is hosted at \url{https://huggingface.co/datasets/wenhuahuo/ShipBenchv2}.

\FloatBarrier
\clearpage
\appendix
\section{Statistical Basis for the Hull-Disturbance Prior}
\label{sec:hull_disturbance_prior}

We quantify the free-surface disturbance prior using ship-length-normalized coordinates $\mathbf{x}^*=\mathbf{x}/L_{pp}$ and wave elevation $f=\eta/L_{pp}$. The local variation measure is $\|\nabla_{\mathbf{x}^*}f\|$. For case $n$ and distance band $j$, let $\mathcal{B}_{n,j}$ contain valid free-surface samples associated with that band and let $\delta_j$ denote its center. The statistic averages gradients within each case and band before assigning equal weight to every case with valid samples:
\begin{equation}
\begin{aligned}
G_n(\delta_j)&=\frac{1}{|\mathcal{B}_{n,j}|}
\sum_{i\in\mathcal{B}_{n,j}}
\left\|\nabla_{\mathbf{x}^*}f_n(\mathbf{x}_i^*)\right\|,\\
G(\delta_j)&=\frac{1}{N_j}\sum_{n\in\mathcal{I}_j}G_n(\delta_j),
\end{aligned}
\label{eq:appendix_gradient_statistics}
\end{equation}
where $\mathcal{I}_j$ is the set of contributing cases and $N_j=|\mathcal{I}_j|$. The analysis comprises 16 cases, including 13 classical-hull cases and 3 fused-hull cases, with Froude numbers ranging from approximately $0.085$ to $0.52$. Free-surface samples use a spacing of $0.005L_{pp}$. Gradients are evaluated with central differences at complete stencils and one-sided differences beside masked locations. The 63 distance bands use finer spacing near the hull, and their centers span $0.0025$ to $1.575$.

An equal-band-weighted least-squares fit in logarithmic space summarizes the ensemble curve by
\begin{equation}
\begin{aligned}
\widehat{G}(\delta)&=\frac{a}{\delta+c},\\
a&=0.0050962,\qquad c=0.016805,
\qquad R_{\log}^2=0.9612.
\end{aligned}
\label{eq:appendix_gradient_fit}
\end{equation}
The fit uses all 63 band centers from $0.0025$ to $1.575$. Its logarithmic coefficient of determination supports an overall decay of mean wave-elevation gradients with distance from the waterline contour.

\begin{figure}[t]
\centering
\includegraphics[width=\linewidth]{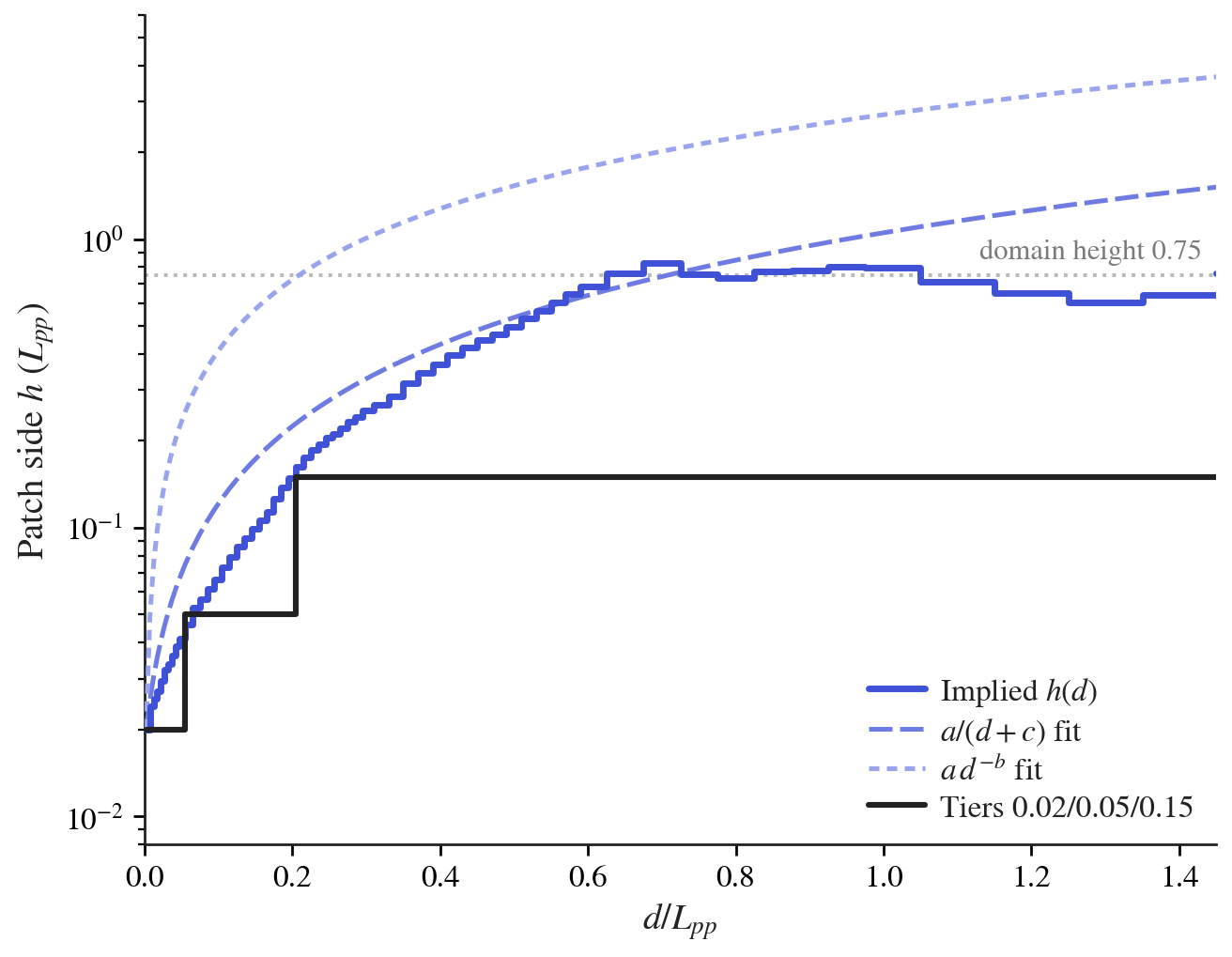}
\caption{Distance-dependent Patch scales inferred from wave-elevation statistics. The fitted curves increase with distance from the hull, while the three-tier APP rule provides fine near-hull resolution and coarser far-field patches.}
\label{fig:appendix_patch_size}
\end{figure}

A local first-order expansion gives the characteristic variation across a Patch as $h^*G(\delta)$, where $h^*=h/L_{pp}$. Assigning sizes under an approximately equal-variation principle therefore yields $h^*\propto1/G$. Using the first band center $\delta_0=0.0025$ and the near-hull size $h_0^*=0.02$ as normalization anchors gives the empirical size curve
\begin{equation}
h_{\mathrm{emp}}^*(\delta_j)
=0.02\,\frac{G(\delta_0)}{G(\delta_j)}.
\label{eq:appendix_empirical_size}
\end{equation}
A direct logarithmic least-squares fit to this curve produces
\begin{equation}
h_{\mathrm{fit}}^*(\delta)
=0.77186(\delta+0.016805),
\qquad R_{\log}^2=0.9612.
\label{eq:appendix_direct_size_fit}
\end{equation}
Figure~\ref{fig:appendix_patch_size} compares the fitted scale curves with the three-tier APP rule. At the two tier transitions, Eq.~\eqref{eq:appendix_direct_size_fit} gives $h_{\mathrm{fit}}^*(0.05)=0.0516$ and $h_{\mathrm{fit}}^*(0.20)=0.1673$. These fitted scales closely motivate the implemented tolerances of $0.05$ and $0.15$ at the corresponding transitions. The far-field tier retains a maximum Patch size of $0.15L_{pp}$ to preserve spatial coverage of the propagating wave system.

The elevation labels enter this retrospective statistical analysis during method development. During training and prediction, distance bands and Patch sizes are computed from the hull waterline geometry and sampling coordinates, with the fitted statistics serving as the empirical basis for the selected tolerances.

\FloatBarrier

\section{KCS Numerical Validation and Production Solver Setup}
\label{sec:kcs_cfd_validation}

We validate the computational fluid dynamics workflow on the benchmark KRISO Container Ship KCS~\cite{kim2001measurement} at a scale ratio of $31.6$, with length between perpendiculars $L_{pp} = 7.2786\text{ m}$, design draught $T = 0.3418\text{ m}$, block coefficient $C_B = 0.6505$, bare-hull wetted area $9.4379\text{ m}^2$, and rudder-equipped reference wetted area $S_0 = 9.5531\text{ m}^2$. The operating condition is $Fr = 0.26$ and $Re = 1.26 \times 10^7$ at oncoming speed $U_\infty = 2.196\text{ m/s}$ in fresh water with $\rho_w = 999.5\text{ kg/m}^3$ and $\nu = 1.27 \times 10^{-6}\text{ m}^2\text{/s}$ on the starboard symmetry domain $y \leq 0$, where full-ship forces equal twice the half-domain integrals. The experimental reference is Tokyo 2015 Workshop Case 2.1, equivalent to Gothenburg 2010 Workshop Case 2.2b~\cite{larsson2013cfd,hino2021tokyo,kim2021kcs}, with total resistance coefficient $C_T \times 10^3 = 3.711$ for the rudder-equipped hull under free sinkage and trim, corresponding to a full-ship resistance $R_T = 85.4\text{ N}$ at dynamic pressure $\tfrac{1}{2}\rho_w U_\infty^2 = 2410.0\text{ Pa}$ and reference area $S_0$. Two physical differences separate the production simulation from the towing-tank test: the computational model uses a bare hull without a rudder, and the production setup fixes the hull at design draught with zero sinkage and zero trim whereas the experiment allows free sinkage and trim. Moreover, resistance validation averages axial forces over the quasi-steady window $t \in [20, 25]\text{ s}$, whereas the ShipBenchv2 dataset entry uses the single terminal snapshot at $t = 25\text{ s}$.

\begin{table}[t]
\centering
\caption{Production numerical solver settings for the KCS baseline simulation in OpenFOAM v2506.}
\label{tab:kcs_solver_setup}
\footnotesize
\setlength{\tabcolsep}{3.5pt}
\begin{tabular}{ll}
\toprule
Component & Production Specification \\
\midrule
Solver and interface & \texttt{interFoam}, Volume of Fluid \\
Turbulence closure & $k$-$\omega$ SST Reynolds-averaged model \\
Computational domain & Starboard half-domain $y \leq 0$ \\
Time integration & Implicit Euler, adaptive $\Delta t$ \\
Time-step bounds & $\Delta t_0 = 10^{-4}\text{ s}$, $t_{\mathrm{end}} = 25\text{ s}$ \\
Courant limits & $\mathrm{Co}_{\max} = 2.0$, $\mathrm{Co}_{\alpha,\max} = 1.0$ \\
Velocity convection & Second-order linear-upwind \\
Phase-fraction advection & van Leer interface compression \\
Gradient and Laplacian & Cell-limited linear, corrected linear \\
PIMPLE coupling & $1$ outer, $1$ inner, $1$ non-orthogonal \\
Parallel execution & $64$ ranks, $8{,}377$ steps, $25{,}889\text{ s}$ \\
Wall $y^+$ on normal mesh & Mean $33.7$, range $0.69\text{--}1116$ \\
\bottomrule
\end{tabular}
\end{table}

Table~\ref{tab:kcs_solver_setup} lists the production solver settings in OpenFOAM v2506~\cite{weller1998tensorial}. The two-phase solver \texttt{interFoam} with Volume of Fluid interface capturing and the $k$-$\omega$ SST turbulence model~\cite{menter1994two} is integrated via the first-order implicit Euler scheme with an initial step of $10^{-4}\text{ s}$, adaptive Courant limits of $2.0$ in the bulk and $1.0$ at the interface, linear-upwind momentum convection, van Leer volume-fraction compression, and PIMPLE coupling with one outer, one inner, and one non-orthogonal corrector without momentum prediction. On $64$ MPI ranks, integrating $8{,}377$ steps to $25\text{ s}$ takes $25{,}889\text{ s}$, or about $7.2\text{ h}$ of wall-clock time.

\begin{table}[t]
\centering
\caption{Mesh discretization tiers, hull attitude configurations, and full-ship total resistance comparisons for KCS at $Fr = 0.26$ and $Re = 1.26 \times 10^7$. Resistance values are time-averaged over the quasi-steady window.}
\label{tab:kcs_mesh_attitude}
\scriptsize
\setlength{\tabcolsep}{1.5pt}
\begin{tabular}{lrll}
\toprule
Configuration & Total Cells & Attitude Mode & $R_T$, $\mathrm{N}$ \\
\midrule
Sparse mesh & $409{,}871$ & Fixed draught & $88.31$ \\
Normal mesh & $1{,}261{,}936$ & Fixed draught & $91.39$ \\
Dense mesh & $3{,}750{,}062$ & Fixed draught & $90.58$ \\
Normal mesh, free attitude & $1{,}261{,}936$ & Free heave and pitch & $88.92$ \\
\midrule
Tokyo 2015 Case 2.1 EFD & Rudder-equipped model & Free heave and pitch & $85.40$ \\
\bottomrule
\end{tabular}
\end{table}

\begin{table}[t]
\centering
\caption{Spatial field differences between the sparse and normal KCS meshes evaluated on the terminal $t = 25\text{ s}$ snapshot.}
\label{tab:kcs_field_diff}
\footnotesize
\setlength{\tabcolsep}{2.8pt}
\begin{tabular}{lrrr}
\toprule
Field Quantity & Normal Peak & RMS Diff. & RMS / Peak \\
\midrule
Wave elevation $\eta$ & $0.1115\text{ m}$ & $1.94 \times 10^{-3}\text{ m}$ & $1.74\%$ \\
Axial velocity $u_f$ & $3.349\text{ m/s}$ & $0.0762\text{ m/s}$ & $2.27\%$ \\
Transverse velocity $v_f$ & $0.815\text{ m/s}$ & $0.0541\text{ m/s}$ & $6.64\%$ \\
Vertical velocity $w_f$ & $0.718\text{ m/s}$ & $0.0201\text{ m/s}$ & $2.80\%$ \\
Dynamic pressure $p_d$ & $836.5\text{ Pa}$ & $27.8\text{ Pa}$ & $3.32\%$ \\
Hull pressure $C_{p,h}$ & Dimensionless & $0.031$ & Normalized \\
\bottomrule
\end{tabular}
\end{table}

To evaluate spatial discretization, we construct sparse, normal, and dense meshes of $409{,}871$, $1{,}261{,}936$, and $3{,}750{,}062$ cells by scaling the background block mesh by $1.5$ between successive tiers under identical refinement zones, boundary layers, and solver settings, as shown in Table~\ref{tab:kcs_mesh_attitude}. Both the sparse and normal meshes pass all OpenFOAM mesh quality checks. The dense mesh yields $90.58\text{ N}$, which is $0.89\%$ below the normal-mesh result. Increasing cell count by $3.1$ times from the sparse mesh to the normal mesh changes the $20\text{--}25\text{ s}$ mean resistance from $88.31\text{ N}$ to $91.39\text{ N}$, corresponding to a $-3.37\%$ relative difference of the sparse tier with respect to the normal tier, while the normal-mesh resistance of $91.39\text{ N}$ with standard deviation $6.82\text{ N}$ and $C_T \times 10^3 = 3.97$ deviates from the experimental benchmark of $85.4\text{ N}$ by $+7.0\%$. On the terminal $t = 25\text{ s}$ snapshot in Table~\ref{tab:kcs_field_diff}, root-mean-square differences between the sparse and normal meshes normalized by normal-mesh peak values are $1.74\%$ for $\eta$, $2.27\%$ for $u_f$, $6.64\%$ for $v_f$, $2.80\%$ for $w_f$, and $3.32\%$ for $p_d$, while the dimensionless hull pressure coefficient $C_{p,h}$ has an RMS difference of $0.031$.

To evaluate hull attitude effects, we compare the fixed-attitude normal mesh against a free sinkage and trim run on the identical $1{,}261{,}936$-cell mesh using two-degree-of-freedom rigid-body heave and pitch motion with Newmark integration, an acceleration relaxation factor of $0.4$, Courant limits of $1.0$ and $0.5$, and two PIMPLE correctors. Over $t \in [20, 24.8]\text{ s}$ in Table~\ref{tab:kcs_mesh_attitude}, free sinkage and trim yields $88.92\text{ N}$ and $C_T \times 10^3 = 3.86$, which is $2.70\%$ lower than the fixed-attitude resistance of $91.39\text{ N}$ and narrows the deviation from the experimental benchmark to $+4.1\%$. While free attitude reduces the resistance discrepancy toward experiment, fixing the design draught on the normal mesh provides a practical compromise that avoids dynamic-mesh cost across $224$ production runs and preserves speed-invariant geometric coordinates for every hull form.

\section{Physical Coupling of Free-Surface Flow and Hull Pressure}
\label{sec:physical_coupling}

This section summarizes the governing equations and interfacial conditions that establish the physical coupling between the free-surface flow field and the wetted-hull surface pressure formulated in the main paper. For a ship advancing at constant forward speed in calm water under fixed design draught and attitude with zero sinkage and zero trim, both target spatial fields are governed by a single incompressible viscous free-surface flow system in the hull-fixed Cartesian reference frame, where $z = 0$ coincides with the undisturbed calm-water plane and the vertical unit vector $\mathbf{e}_z$ points upward. Within the water phase of constant density $\rho$ and dynamic viscosity $\mu$ under gravitational acceleration $g$, the velocity field $\mathbf{u} = [u, v, w]^{\mathsf{T}}$ and total pressure $p$ satisfy the incompressibility constraint and the momentum balance equation, and taking the divergence of the momentum equation under $\nabla \cdot \mathbf{u} = 0$ yields the pressure Poisson equation that directly couples spatial pressure variations to velocity gradients:
\begin{equation}
\begin{aligned}
\nabla \cdot \mathbf{u} &= 0, \quad
\rho \left( \partial_t \mathbf{u} + \mathbf{u} \cdot \nabla \mathbf{u} \right) = -\nabla p + \mu \nabla^2 \mathbf{u} - \rho g \mathbf{e}_z, \\
\nabla^2 p &= -\rho \nabla \mathbf{u} : (\nabla \mathbf{u})^{\mathsf{T}} = -\rho \sum_{i,j=1}^{3} \frac{\partial u_j}{\partial x_i} \frac{\partial u_i}{\partial x_j}.
\end{aligned}
\label{eq:water_governing}
\end{equation}
On the deformed free surface $z = \eta(x, y, t)$, under a free-surface model that neglects surface tension and air-side viscous stresses, the wave elevation $\eta$, the surface velocity $\mathbf{u}_f = [u_f, v_f, w_f]^{\mathsf{T}}$, and the interfacial stress satisfy the kinematic boundary condition and the dynamic stress balance:
\begin{equation}
\begin{aligned}
\partial_t \eta + u_f \partial_x \eta + v_f \partial_y \eta &= w_f, \\
(-p \mathbf{I} + \boldsymbol{\tau}) \mathbf{n}_f &= -p_{\mathrm{atm}} \mathbf{n}_f,
\end{aligned}
\label{eq:free_surface_bc}
\end{equation}
where the subscript $f$ denotes evaluation on $z = \eta(x, y, t)$, $\mathbf{I}$ is the second-order identity tensor, $\boldsymbol{\tau} = \mu (\nabla \mathbf{u} + \nabla \mathbf{u}^{\mathsf{T}})$ is the viscous stress tensor, $\mathbf{n}_f$ is the free-surface unit normal vector, and $p_{\mathrm{atm}}$ is the atmospheric pressure. Meanwhile, the hull surface pressure $p_h = p|_{S_h}$ is the boundary restriction of this same three-dimensional pressure field $p$ onto the wetted hull surface $S_h$. Together, Eqs.~\eqref{eq:water_governing} and~\eqref{eq:free_surface_bc} tie the wave elevation to the surface velocity through the kinematic condition, couple the interfacial stress condition to the bulk pressure field, and restrict that shared pressure field to $S_h$. Given the hull geometry $\mathcal{G}$, solid-wall boundary conditions on $S_h$, and dimensionless sailing parameters $Fr$ and $Re$, the free-surface flow variables and the wetted-hull surface pressure are therefore coupled spatial responses of a shared underlying flow solution operator $\mathcal{S}$, which motivates the composite dual-domain operator $\mathcal{T} = (\mathcal{O}_f, \mathcal{O}_h) \circ \mathcal{S}$ defined in the main paper.

\section{ShipBenchv2 Construction Details}
\label{sec:shipbenchv2_details}

\subsection{Inter-Hull Geometric Morphing}
\label{sec:appendix_hull_morphing}

To construct intermediate hull geometries between distinct vessel families, each of the $11$ classic parent hulls is resampled onto a common parametric grid of $160$ longitudinal stations along its axial extent and a two-segment sectional arc-length coordinate comprising $60$ points from the keel centerline to the design waterline and $20$ points from the design waterline to the deck centerline. Transverse section planes are used over the main hull body for $u < 0.9$, while a vertical plane fan pivoting around the station at $u = 0.9$ resolves the curved bow overhang and closes onto the stem profile at the centerplane, preserving single-loop section topology across bulbous and flared bows. For parent hulls $A$ and $B$ with ship-length-normalized surface grids $\widetilde{\mathbf{P}}_A(u, v)$ and $\widetilde{\mathbf{P}}_B(u, v)$, we linearly blend their coordinates with weights $w \in \{0.25, 0.50, 0.75\}$ and rescale by the interpolated hull length $L_{pp,w}$:
\begin{equation}
\begin{aligned}
\mathbf{P}_w(u, v) &= L_{pp,w}\Big[(1 - w)\,\widetilde{\mathbf{P}}_A(u, v) + w\,\widetilde{\mathbf{P}}_B(u, v)\Big], \\
L_{pp,w} &= (1 - w)\,L_{pp,A} + w\,L_{pp,B}, \\
Fr_w &= (1 - w)\,Fr_A + w\,Fr_B,
\end{aligned}
\label{eq:hull_morphing}
\end{equation}
where $Fr_w$ is the interpolated design Froude number and the blended waterline contour defines the new design draught. The half-hull grid is mirrored across the symmetry plane $y = 0$ and sealed at both ends to form a watertight full-hull mesh.

\begin{figure}[t]
\centering
\includegraphics[width=\linewidth]{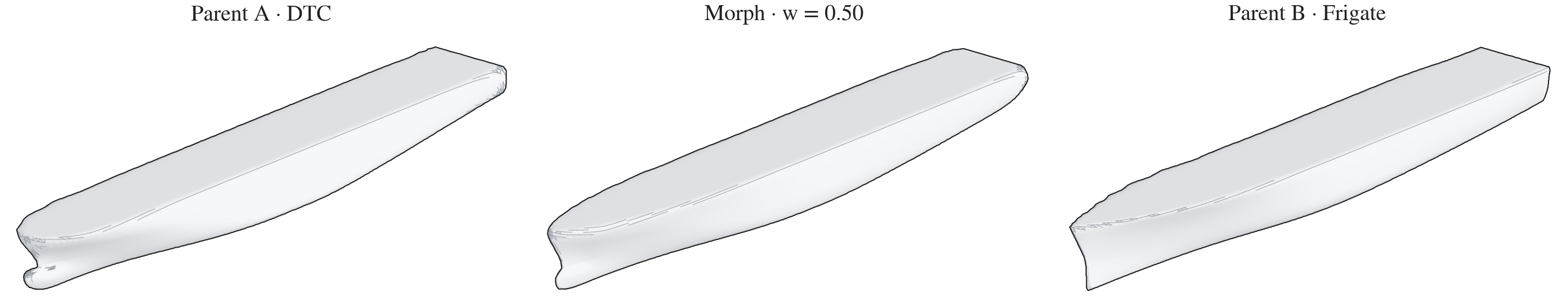}\\[2pt]
\includegraphics[width=\linewidth]{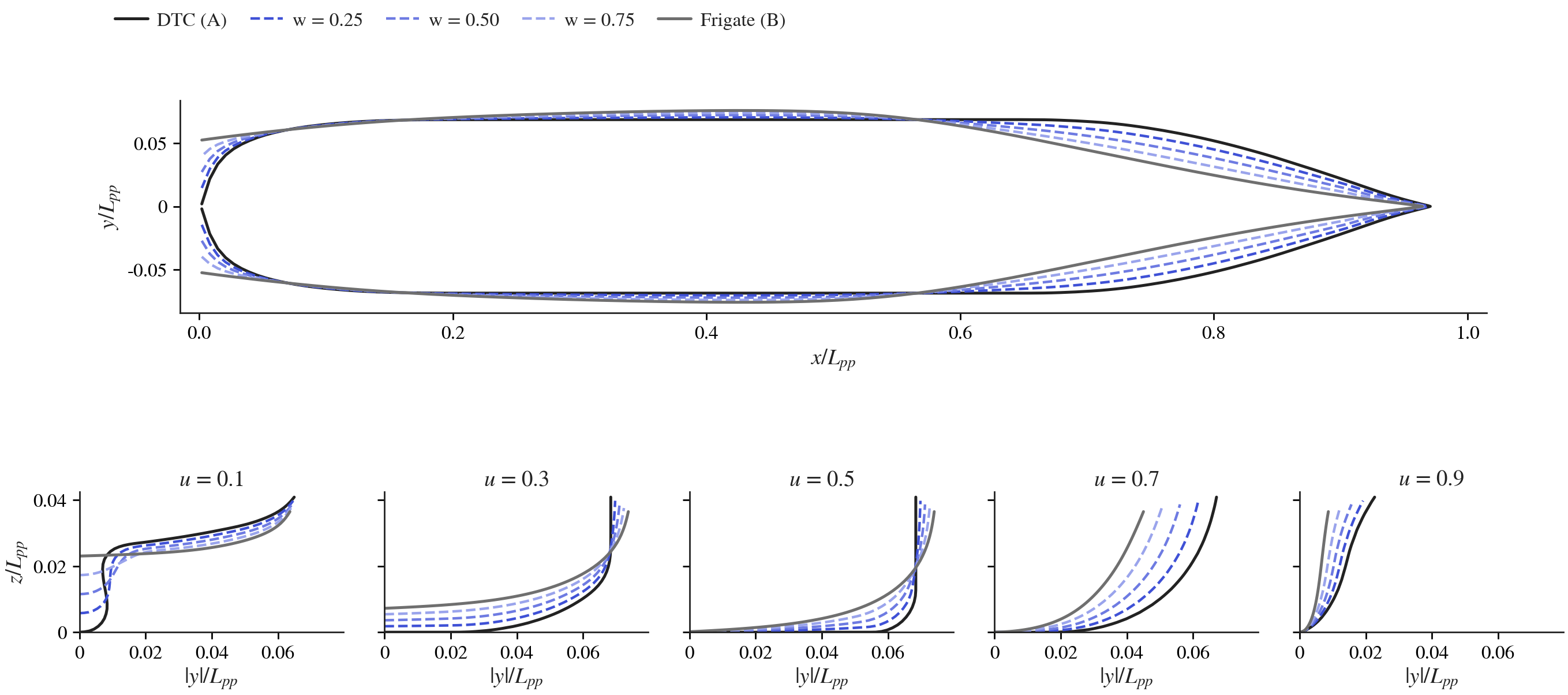}\\[6pt]
\includegraphics[width=\linewidth]{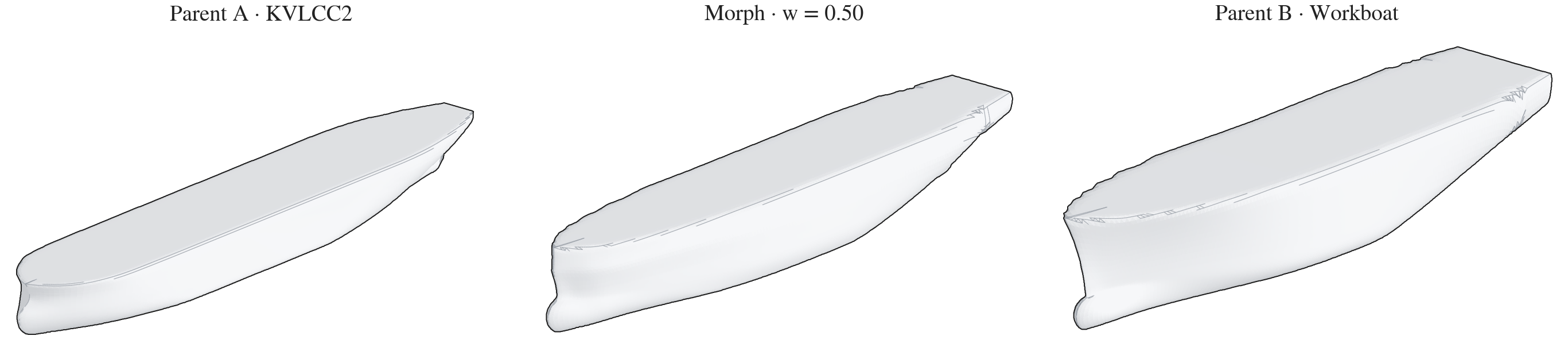}\\[2pt]
\includegraphics[width=\linewidth]{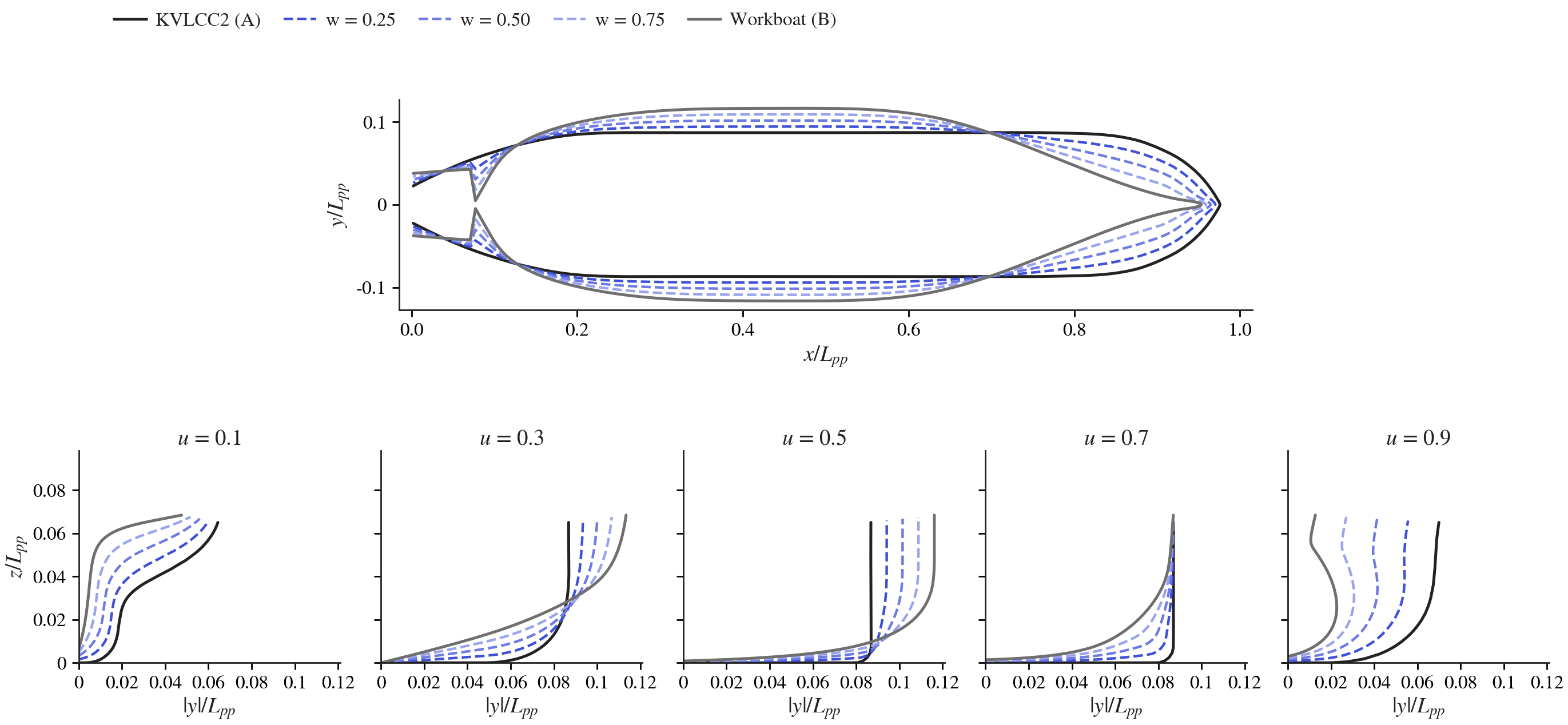}
\caption{Inter-hull morphing examples between the container ship DTC and the naval frigate in the upper two panels, and between the full-form tanker KVLCC2 and the wide-beam workboat in the lower two panels. Within each pair, the upper view compares the three-dimensional hull surfaces of the two parent vessels and the intermediate morphed geometry at $w = 0.50$, while the lower view shows the ship-length-normalized design waterline contours and transverse body-plan sections at stations $u \in \{0.1, 0.3, 0.5, 0.7, 0.9\}$ across $w \in \{0.25, 0.50, 0.75\}$.}
\label{fig:morph_examples}
\end{figure}

Figure~\ref{fig:morph_examples} illustrates two representative cross-family morphing pairs: blending the container ship DTC with the naval frigate, and blending the tanker KVLCC2 with the workboat. Across both pairs, the three-dimensional hull surfaces, design waterlines, and transverse body-plan sections transition smoothly and monotonically between parent vessels with distinct bow shapes, midship fullness, and stern configurations. Pairing all $11$ classic hulls across the three weights yields $55$ parent pairs and $165$ morphed hulls, all $165$ of which pass automated geometric verification for watertight closure, single-component connectivity, positive enclosed volume, endpoint reconstruction consistency, and weight monotonicity, with $158$ morphed-hull cases entering the final dataset.

\subsection{Numerical Production Protocol}
\label{sec:appendix_production_protocol}

Before batch production, we validate the numerical setup on the KCS hull at $Fr = 0.26$ and $Re = 1.26 \times 10^7$ against the Tokyo 2015 Workshop Case 2.1 towing-tank benchmark~\cite{larsson2013cfd,hino2021tokyo,kim2021kcs} and transfer the verified meshing and solver template to all remaining hulls. As detailed in Tables~\ref{tab:kcs_solver_setup}--\ref{tab:kcs_field_diff} of Appendix~\ref{sec:kcs_cfd_validation}, comparing sparse, normal, and dense meshes alongside fixed attitude versus free sinkage and trim shows that the normal mesh tier of $1{,}261{,}936$ cells lies within $0.89\%$ of the dense-mesh resistance and keeps root-mean-square differences in wave elevation and axial velocity relative to the sparse mesh within $1.74\%\text{--}2.27\%$ of their peaks, while fixing the design draught shifts resistance by $2.70\%$ relative to free heave and pitch. We therefore adopt the normal mesh tier and fixed design draught with zero sinkage and zero trim as a validated engineering trade-off that bounds discretization and attitude differences at a few percent, lowers batch computational cost across $224$ runs, and keeps geometric coordinates invariant across speeds for each hull form.

All production simulations run in OpenFOAM v2506~\cite{weller1998tensorial} using the two-phase incompressible solver \texttt{interFoam} with Volume of Fluid interface capturing and the $k$-$\omega$ SST Reynolds-averaged turbulence model~\cite{menter1994two} on a starboard half-domain $y \leq 0$ across $64$ MPI ranks, following the numerical schemes, Courant limits, and PIMPLE settings listed in Table~\ref{tab:kcs_solver_setup}. A unified meshing workflow generates $1.20 \times 10^6$ to $1.67 \times 10^6$ cells per production case. Each simulation is marched in time from rest under fixed design draught to a quasi-steady snapshot: KCS is integrated for $25\text{ s}$, corresponding to $7.54\,L_{pp}/U_\infty$, and all remaining cases are scaled by convective time $L_{pp}/U_\infty$ to a median duration of $7.50\,L_{pp}/U_\infty$ across $7.13\text{--}12.07\,L_{pp}/U_\infty$. At the terminal snapshot, wave elevation $\eta$ is extracted at water volume fraction $\alpha_w = 0.5$ relative to the design draught $T$ and interpolated with velocity and dynamic pressure onto a $701 \times 151$ grid with spacing $0.005\,L_{pp}$ over $x/L_{pp} \in [-1.5, 2.0]$ and $y/L_{pp} \in [-0.75, 0]$ outside the projected waterline contour, while wetted-hull dynamic pressures below $z \leq T$ are area-weighted onto surface vertices.

\section{Additional Qualitative Results}
\label{sec:additional_qualitative}

\begin{figure*}[t]
\centering
\includegraphics[width=\textwidth]{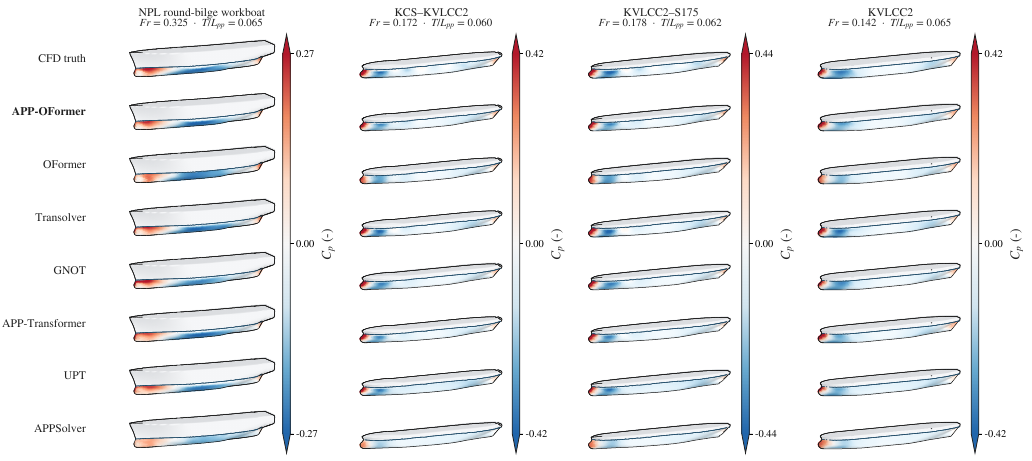}
\caption{Qualitative hull-pressure comparison across four hull forms and sailing conditions. APP-OFormer captures the bow pressure peaks and the low-pressure distributions along the wetted hull.}
\label{fig:main_hull_comparison}
\end{figure*}

Figure~\ref{fig:main_hull_comparison} compares wetted-hull surface pressure predictions across diverse hull geometries and sailing conditions.

\section{Additional Experimental Details}
\label{sec:additional_exp_details}

Each training and evaluation job is executed on a single compute node equipped with one NVIDIA RTX A6000 GPU, $32\text{ GB}$ of host memory, and $8$ CPU threads. Across the three benchmark splits of ShipBenchv2, full-density evaluation at stride $1$ aggregates predictions over all valid spatial query points in each held-out set. Specifically, the $34$ held-out validation cases of the primary random split contain a pooled total of $3{,}512{,}635$ valid free-surface evaluation points and $601{,}525$ wetted-hull surface vertices at stride $1$. For the generalization splits, the $6$ held-out KVLCC2 cases in the leave-one-hull-out split comprise $614{,}491$ valid free-surface points, and the $11$ held-out design-speed cases in the leave-design-Froude-out split comprise $1{,}134{,}710$ valid free-surface points. During training, each epoch traverses every training snapshot once with a batch size of $1$, resulting in $19{,}000$, $21{,}800$, and $21{,}300$ optimization steps over $100$ epochs on the random, leave-one-hull-out, and leave-design-Froude-out splits, respectively. Full-density inference evaluates spatial queries in blocks of $20{,}000$ coordinates without inter-query self-attention.

\FloatBarrier
{\small
    \bibliographystyle{ieeenat_fullname}
    \bibliography{main}

@String(CVPR= {IEEE Conf. Comput. Vis. Pattern Recog.})

@String(ICCV= {Int. Conf. Comput. Vis.})

@String(NIPS= {Adv. Neural Inform. Process. Syst.})

@String(ICLR = {Int. Conf. Learn. Represent.})

@String(CVPR  = {CVPR})

@String(ICCV  = {ICCV})

@String(NIPS  = {NeurIPS})

@String(ICLR  = {ICLR})

@incollection{larsson2013cfd,
  author    = {Lars Larsson and Frederick Stern and Michel Visonneau},
  title     = {{CFD} in Ship Hydrodynamics---Results of the {Gothenburg} 2010 Workshop},
  booktitle = {Computational Methods in Applied Sciences},
  publisher = {Springer Netherlands},
  pages     = {237--259},
  year      = {2013},
  doi       = {10.1007/978-94-007-6143-8_14}
}

@article{campana2006shape,
  author  = {Emilio F. Campana and Daniele Peri and Yusuke Tahara and Frederick Stern},
  title   = {Shape optimization in ship hydrodynamics using computational fluid dynamics},
  journal = {Computer Methods in Applied Mechanics and Engineering},
  volume  = {196},
  number  = {1-3},
  pages   = {634--651},
  year    = {2006},
  doi     = {10.1016/j.cma.2006.06.003}
}

@article{kovachki2023neural,
  author  = {Nikola Kovachki and Zongyi Li and Burigede Liu and Kamyar Azizzadenesheli and Kaushik Bhattacharya and Andrew Stuart and Anima Anandkumar},
  title   = {Neural Operator: Learning Maps Between Function Spaces With Applications to {PDEs}},
  journal = {Journal of Machine Learning Research},
  volume  = {24},
  number  = {89},
  pages   = {1--97},
  year    = {2023},
  eprint  = {2108.08481},
  archivePrefix = {arXiv},
  doi     = {10.5555/3648699.3648788}
}

@article{li2020graphkernel,
  author        = {Zongyi Li and Nikola Kovachki and Kamyar Azizzadenesheli and Burigede Liu and Kaushik Bhattacharya and Andrew Stuart and Anima Anandkumar},
  title         = {Neural Operator: Graph Kernel Network for Partial Differential Equations},
  journal       = {arXiv preprint arXiv:2003.03485},
  year          = {2020},
  eprint        = {2003.03485},
  archivePrefix = {arXiv}
}

@inproceedings{li2021fno,
  author    = {Zongyi Li and Nikola Kovachki and Kamyar Azizzadenesheli and Burigede Liu and Kaushik Bhattacharya and Andrew Stuart and Anima Anandkumar},
  title     = {Fourier Neural Operator for Parametric Partial Differential Equations},
  booktitle = ICLR,
  year      = {2021},
  eprint    = {2010.08895},
  archivePrefix = {arXiv}
}

@article{lu2021deeponet,
  author  = {Lu Lu and Pengzhan Jin and Guofei Pang and Zhongqiang Zhang and George Em Karniadakis},
  title   = {Learning nonlinear operators via {DeepONet} based on the universal approximation theorem of operators},
  journal = {Nature Machine Intelligence},
  volume  = {3},
  number  = {3},
  pages   = {218--229},
  year    = {2021},
  doi     = {10.1038/s42256-021-00302-5}
}

@article{li2023oformer,
  author  = {Zijie Li and Kazem Meidani and Amir Barati Farimani},
  title   = {Transformer for Partial Differential Equations' Operator Learning},
  journal = {Transactions on Machine Learning Research},
  year    = {2023},
  eprint  = {2205.13671},
  archivePrefix = {arXiv}
}

@inproceedings{hao2023gnot,
  author    = {Zhongkai Hao and Zhengyi Wang and Hang Su and Chengyang Ying and Yinpeng Dong and Songming Liu and Ze Cheng and Jian Song and Jun Zhu},
  title     = {{GNOT}: A General Neural Operator Transformer for Operator Learning},
  booktitle = {Proceedings of the 40th International Conference on Machine Learning},
  pages     = {12556--12569},
  year      = {2023},
  eprint    = {2302.14376},
  archivePrefix = {arXiv}
}

@inproceedings{li2023gino,
  author        = {Zongyi Li and Nikola Kovachki and Chris Choy and Boyi Li and Jean Kossaifi and Shourya Otta and Mohammad Amin Nabian and Maximilian Stadler and Christian Hundt and Kamyar Azizzadenesheli and Animashree Anandkumar},
  title         = {Geometry-Informed Neural Operator for Large-Scale {3D} {PDEs}},
  booktitle     = NIPS,
  volume        = {36},
  pages         = {35836--35854},
  year          = {2023},
  eprint        = {2309.00583},
  archivePrefix = {arXiv},
  doi           = {10.52202/075280-1556}
}

@inproceedings{wu2024transolver,
  author    = {Haixu Wu and Huakun Luo and Haowen Wang and Jianmin Wang and Mingsheng Long},
  title     = {Transolver: A Fast Transformer Solver for {PDEs} on General Geometries},
  booktitle = {Proceedings of the 41st International Conference on Machine Learning},
  year      = {2024},
  eprint    = {2402.02366},
  archivePrefix = {arXiv}
}

@inproceedings{alkin2024upt,
  author    = {Benedikt Alkin and Andreas F{\"u}rst and Simon Schmid and Lukas Gruber and Markus Holzleitner and Johannes Brandstetter},
  title     = {Universal Physics Transformers: A Framework For Efficiently Scaling Neural Operators},
  booktitle = NIPS,
  volume    = {37},
  year      = {2024},
  doi       = {10.52202/079017-0793}
}

@article{holtrop1978statistical,
  author  = {J. Holtrop and G. G. J. Mennen},
  title   = {A statistical power prediction method},
  journal = {International Shipbuilding Progress},
  volume  = {25},
  number  = {290},
  pages   = {253--256},
  year    = {1978},
  doi     = {10.3233/isp-1978-2529001}
}

@article{holtrop1982approximate,
  author  = {J. Holtrop and G. G. J. Mennen},
  title   = {An approximate power prediction method},
  journal = {International Shipbuilding Progress},
  volume  = {29},
  number  = {335},
  pages   = {166--170},
  year    = {1982},
  doi     = {10.3233/isp-1982-2933501}
}

@article{savitsky1964hydrodynamic,
  author  = {Daniel Savitsky},
  title   = {Hydrodynamic Design of Planing Hulls},
  journal = {Marine Technology and SNAME News},
  volume  = {1},
  number  = {4},
  pages   = {71--95},
  year    = {1964},
  doi     = {10.5957/mt1.1964.1.4.71}
}

@article{peri2024machine,
  author  = {Daniele Peri},
  title   = {Machine learning algorithms in ship design optimization},
  journal = {Ship Technology Research},
  volume  = {71},
  number  = {1},
  pages   = {1--13},
  year    = {2024},
  doi     = {10.1080/09377255.2023.2250160}
}

@article{liu2022multifidelity,
  author  = {Xinwang Liu and Weiwen Zhao and Decheng Wan},
  title   = {Multi-fidelity {Co-Kriging} surrogate model for ship hull form optimization},
  journal = {Ocean Engineering},
  volume  = {243},
  pages   = {110239},
  year    = {2022},
  doi     = {10.1016/j.oceaneng.2021.110239}
}

@inproceedings{bagazinski2023shipd,
  author    = {Noah J. Bagazinski and Faez Ahmed},
  title     = {{Ship-D}: Ship Hull Dataset for Design Optimization Using Machine Learning},
  booktitle = {Proceedings of the ASME International Design Engineering Technical Conferences and Computers and Information in Engineering Conference},
  year      = {2023},
  doi       = {10.1115/detc2023-117003}
}

@article{cepowski2020prediction,
  author  = {Tomasz Cepowski},
  title   = {The prediction of ship added resistance at the preliminary design stage by the use of an artificial neural network},
  journal = {Ocean Engineering},
  volume  = {195},
  pages   = {106657},
  year    = {2020},
  doi     = {10.1016/j.oceaneng.2019.106657}
}

@article{ao2022artificial,
  author  = {Yu Ao and Yunbo Li and Jiaye Gong and Shaofan Li},
  title   = {Artificial Intelligence Design for Ship Structures: A Variant Multiple-Input Neural Network-Based Ship Resistance Prediction},
  journal = {Journal of Mechanical Design},
  volume  = {144},
  number  = {9},
  pages   = {091707},
  year    = {2022},
  doi     = {10.1115/1.4053816}
}

@article{lee2023transfer,
  author  = {Min-Kyung Lee and Inwon Lee},
  title   = {Transfer Learning with Deep Neural Network toward the Prediction of Wake Flow Characteristics of Containerships},
  journal = {Journal of Marine Science and Engineering},
  volume  = {11},
  number  = {10},
  pages   = {1898},
  year    = {2023},
  doi     = {10.3390/jmse11101898}
}

@article{odendaal2026shipnet,
  author        = {Kirsten Odendaal and George Drakoulas},
  title         = {{ShipNet}: A Geometric Deep Learning Surrogate for Real-Time Ship Hydrodynamics},
  journal       = {arXiv preprint arXiv:2606.15356},
  year          = {2026},
  eprint        = {2606.15356},
  archivePrefix = {arXiv}
}

@article{li2022geofno,
  author        = {Zongyi Li and Daniel Zhengyu Huang and Burigede Liu and Anima Anandkumar},
  title         = {Fourier Neural Operator with Learned Deformations for {PDEs} on General Geometries},
  journal       = {arXiv preprint arXiv:2207.05209},
  year          = {2022},
  eprint        = {2207.05209},
  archivePrefix = {arXiv}
}

@article{tripura2023wno,
  author        = {Tapas Tripura and Souvik Chakraborty},
  title         = {Wavelet Neural Operator for solving parametric partial differential equations in computational mechanics problems},
  journal       = {Computer Methods in Applied Mechanics and Engineering},
  volume        = {404},
  pages         = {115783},
  year          = {2023},
  eprint        = {2205.02191},
  archivePrefix = {arXiv},
  doi           = {10.1016/j.cma.2022.115783}
}

@article{rahman2022uno,
  author        = {Md Ashiqur Rahman and Zachary E. Ross and Kamyar Azizzadenesheli},
  title         = {{U-NO}: {U}-shaped Neural Operators},
  journal       = {Transactions on Machine Learning Research},
  year          = {2022},
  eprint        = {2204.11127},
  archivePrefix = {arXiv}
}

@article{wen2022ufno,
  author        = {Gege Wen and Zongyi Li and Kamyar Azizzadenesheli and Anima Anandkumar and Sally M. Benson},
  title         = {{U-FNO}---An enhanced {Fourier} neural operator-based deep-learning model for multiphase flow},
  journal       = {Advances in Water Resources},
  volume        = {163},
  pages         = {104180},
  year          = {2022},
  eprint        = {2109.03697},
  archivePrefix = {arXiv},
  doi           = {10.1016/j.advwatres.2022.104180}
}

@inproceedings{raonic2023cno,
  author        = {Bogdan Raoni{\'c} and Roberto Molinaro and Tim De Ryck and Tobias Rohner and Francesca Bartolucci and Rima Alaifari and Siddhartha Mishra and Emmanuel de B{\'e}zenac},
  title         = {Convolutional Neural Operators for robust and accurate learning of {PDEs}},
  booktitle     = NIPS,
  volume        = {36},
  pages         = {77187--77200},
  year          = {2023},
  eprint        = {2302.01178},
  archivePrefix = {arXiv},
  doi           = {10.52202/075280-3376}
}

@article{berner2025principled,
  author        = {Julius Berner and Miguel Liu-Schiaffini and Jean Kossaifi and Valentin Duruisseaux and Boris Bonev and Kamyar Azizzadenesheli and Anima Anandkumar},
  title         = {Principled Approaches for Extending Neural Architectures to Function Spaces for Operator Learning},
  journal       = {arXiv preprint arXiv:2506.10973},
  year          = {2025},
  eprint        = {2506.10973},
  archivePrefix = {arXiv}
}

@article{calvello2024continuum,
  author        = {Edoardo Calvello and Nikola B. Kovachki and Matthew E. Levine and Andrew M. Stuart},
  title         = {Continuum Attention for Neural Operators},
  journal       = {arXiv preprint arXiv:2406.06486},
  year          = {2024},
  eprint        = {2406.06486},
  archivePrefix = {arXiv}
}

@inproceedings{serrano2023coral,
  author    = {Louis Serrano and Lise Le Boudec and Armand Kassa{\"i} Koupa{\"i} and Thomas X. Wang and Yuan Yin and Jean-No{\"e}l Vittaut and Patrick Gallinari},
  title     = {Operator Learning with Neural Fields: Tackling {PDEs} on General Geometries},
  booktitle = NIPS,
  volume    = {36},
  pages     = {70581--70611},
  year      = {2023},
  doi       = {10.52202/075280-3093}
}

@inproceedings{cao2021choose,
  author        = {Shuhao Cao},
  title         = {Choose a Transformer: {Fourier} or {Galerkin}},
  booktitle     = NIPS,
  volume        = {34},
  year          = {2021},
  eprint        = {2105.14995},
  archivePrefix = {arXiv}
}

@inproceedings{dosovitskiy2021vit,
  author        = {Alexey Dosovitskiy and Lucas Beyer and Alexander Kolesnikov and Dirk Weissenborn and Xiaohua Zhai and Thomas Unterthiner and Mostafa Dehghani and Matthias Minderer and Georg Heigold and Sylvain Gelly and Jakob Uszkoreit and Neil Houlsby},
  title         = {An Image is Worth 16x16 Words: Transformers for Image Recognition at Scale},
  booktitle     = ICLR,
  year          = {2021},
  eprint        = {2010.11929},
  archivePrefix = {arXiv}
}

@inproceedings{tang2022quadtree,
  author        = {Shitao Tang and Jiahui Zhang and Siyu Zhu and Ping Tan},
  title         = {{QuadTree} Attention for Vision Transformers},
  booktitle     = ICLR,
  year          = {2022},
  eprint        = {2201.02767},
  archivePrefix = {arXiv}
}

@inproceedings{rao2021dynamicvit,
  author        = {Yongming Rao and Wenliang Zhao and Benlin Liu and Jiwen Lu and Jie Zhou and Cho-Jui Hsieh},
  title         = {{DynamicViT}: Efficient Vision Transformers with Dynamic Token Sparsification},
  booktitle     = NIPS,
  volume        = {34},
  year          = {2021},
  eprint        = {2106.02034},
  archivePrefix = {arXiv}
}

@inproceedings{zhang2024adaptive,
  author        = {Enzhi Zhang and Isaac Lyngaas and Peng Chen and Xiao Wang and Jun Igarashi and Yuankai Huo and Masaharu Munetomo and Mohamed Wahib},
  title         = {Adaptive Patching for High-resolution Image Segmentation with Transformers},
  booktitle     = {SC24: International Conference for High Performance Computing, Networking, Storage and Analysis},
  pages         = {1--16},
  year          = {2024},
  eprint        = {2404.09707},
  archivePrefix = {arXiv},
  doi           = {10.1109/sc41406.2024.00082}
}

@article{choudhury2025apt,
  author        = {Rohan Choudhury and JungEun Kim and Jinhyung Park and Eunho Yang and L{\'a}szl{\'o} A. Jeni and Kris M. Kitani},
  title         = {Accelerating Vision Transformers with Adaptive Patch Sizes},
  journal       = {arXiv preprint arXiv:2510.18091},
  year          = {2025},
  eprint        = {2510.18091},
  archivePrefix = {arXiv}
}

@inproceedings{xu2025amrtransformer,
  author        = {Zeyi Xu and Jinfan Liu and Kuangxu Chen and Ye Chen and Zhangli Hu and Bingbing Ni},
  title         = {{AMR-Transformer}: Enabling Efficient Long-range Interaction for Complex Neural Fluid Simulation},
  booktitle     = CVPR,
  pages         = {5804--5813},
  year          = {2025},
  eprint        = {2503.10257},
  archivePrefix = {arXiv},
  doi           = {10.1109/cvpr52734.2025.00545}
}

@article{zhuang2026wamrvit,
  author        = {Yilin Zhuang and Noah Zambrano and Karthik Duraisamy},
  title         = {Dynamic Quadtree Tokenization and Transformer for Adaptive Mesh {PDE} Forecasting},
  journal       = {arXiv preprint arXiv:2610.04044},
  year          = {2026},
  eprint        = {2610.04044},
  archivePrefix = {arXiv}
}

@article{qin2026scalesplit,
  author        = {Shaoxiang Qin and Yucheng Zhao and Zongyi Li and Liangzhu Leon Wang and Xiongye Xiao},
  title         = {Scale-Split Neural Operator for Memory- and Data-Efficient {3D} Turbulence Prediction},
  journal       = {arXiv preprint arXiv:2609.38977},
  year          = {2026},
  eprint        = {2609.38977},
  archivePrefix = {arXiv}
}

@inproceedings{ho2020ddpm,
  author        = {Jonathan Ho and Ajay Jain and Pieter Abbeel},
  title         = {Denoising Diffusion Probabilistic Models},
  booktitle     = NIPS,
  volume        = {33},
  pages         = {6840--6851},
  year          = {2020},
  eprint        = {2006.11239},
  archivePrefix = {arXiv},
  doi           = {10.48550/arXiv.2006.11239}
}

@inproceedings{tancik2020fourier,
  author        = {Matthew Tancik and Pratul P. Srinivasan and Ben Mildenhall and Sara Fridovich-Keil and Nithin Raghavan and Utkarsh Singhal and Ravi Ramamoorthi and Jonathan T. Barron and Ren Ng},
  title         = {Fourier Features Let Networks Learn High Frequency Functions in Low Dimensional Domains},
  booktitle     = NIPS,
  volume        = {33},
  pages         = {7537--7547},
  year          = {2020},
  eprint        = {2006.10739},
  archivePrefix = {arXiv},
  doi           = {10.48550/arXiv.2006.10739}
}

@inproceedings{zhang2023controlnet,
  author        = {Lvmin Zhang and Anyi Rao and Maneesh Agrawala},
  title         = {Adding Conditional Control to Text-to-Image Diffusion Models},
  booktitle     = ICCV,
  pages         = {3813--3824},
  year          = {2023},
  eprint        = {2302.05543},
  archivePrefix = {arXiv},
  doi           = {10.1109/iccv51070.2023.00355}
}

@article{huo2026nl2hull,
  author        = {Wenhua Huo and Fenglei Han and Wangyuan Zhao and Jialin Wu and Jiayi Han},
  title         = {{NL2Hull}: A Natural Language-Driven Constrained Ship Design Decision Framework},
  journal       = {arXiv preprint arXiv:2610.09896},
  year          = {2026},
  eprint        = {2610.09896},
  archivePrefix = {arXiv}
}

@article{sederberg1986ffd,
  author  = {Thomas W. Sederberg and Scott R. Parry},
  title   = {Free-form deformation of solid geometric models},
  journal = {ACM SIGGRAPH Computer Graphics},
  volume  = {20},
  number  = {4},
  pages   = {151--160},
  year    = {1986},
  doi     = {10.1145/15886.15903}
}

@article{kim2001measurement,
  author  = {W. J. Kim and S. H. Van and D. H. Kim},
  title   = {Measurement of flows around modern commercial ship models},
  journal = {Experiments in Fluids},
  volume  = {31},
  number  = {5},
  pages   = {567--578},
  year    = {2001},
  doi     = {10.1007/s003480100332}
}

@incollection{hino2021tokyo,
  author    = {Takanori Hino and Nobuyuki Hirata and Frederick Stern and Lars Larsson and Michel Visonneau and Jin Kim},
  title     = {Introduction, Conclusions and Recommendations},
  booktitle = {Numerical Ship Hydrodynamics: An Assessment of the {Tokyo} 2015 Workshop},
  publisher = {Springer International Publishing},
  pages     = {1--21},
  year      = {2021},
  doi       = {10.1007/978-3-030-47572-7_1}
}

@incollection{kim2021kcs,
  author    = {Jin Kim},
  title     = {Experimental Data for {KCS} Resistance, Sinkage, Trim, and Self-propulsion},
  booktitle = {Numerical Ship Hydrodynamics: An Assessment of the {Tokyo} 2015 Workshop},
  publisher = {Springer International Publishing},
  pages     = {53--59},
  year      = {2021},
  doi       = {10.1007/978-3-030-47572-7_3}
}

@article{weller1998tensorial,
  author  = {H. G. Weller and G. Tabor and H. Jasak and C. Fureby},
  title   = {A tensorial approach to computational continuum mechanics using object-oriented techniques},
  journal = {Computers in Physics},
  volume  = {12},
  number  = {6},
  pages   = {620--631},
  year    = {1998},
  doi     = {10.1063/1.168744}
}

@article{menter1994two,
  author  = {F. R. Menter},
  title   = {Two-equation eddy-viscosity turbulence models for engineering applications},
  journal = {AIAA Journal},
  volume  = {32},
  number  = {8},
  pages   = {1598--1605},
  year    = {1994},
  doi     = {10.2514/3.12149}
}

@article{floater2005surface,
  title={Surface parameterization: a tutorial and survey},
  author={Floater, Michael S and Hormann, Kai},
  journal={Advances in multiresolution for geometric modelling},
  pages={157--186},
  year={2005},
  publisher={Springer}
}

@article{huo2026appsolver,
  author        = {Wenhua Huo and Fenglei Han and Wangyuan Zhao and Xiao Peng and Chunhui Wang and Jialin Wu and Jiayi Han},
  title         = {{APPSolver}: Adaptive Patch Partitioning for Point-Wise Ship Flow Prediction on Unstructured Meshes},
  journal       = {arXiv preprint arXiv:2608.29355},
  year          = {2026},
  eprint        = {2608.29355},
  archivePrefix = {arXiv},
  doi           = {10.48550/arXiv.2608.29355}
}
}
\end{document}